\documentclass[11pt,a4paper,
reqno]{amsart}                 
\usepackage[T1]{fontenc}                   
\usepackage[utf8]{inputenc}                 
\usepackage[english]{babel}    
 \usepackage{csquotes}
\usepackage{graphicx}                      %
\usepackage[font=small]{quoting}    
\usepackage{float}
\usepackage{caption}  
\usepackage[top=1.4in,bottom=1.6in,left=1.in,right=1.in]{geometry}                
\usepackage{verbatim}
\usepackage{color}
\usepackage{xcolor}
\usepackage{bm}
\usepackage{picture}
\usepackage{amsmath,amsthm,amsfonts,amssymb}
\usepackage{comment}
\usepackage{amsmath,amssymb}
\usepackage{tikz}
\usetikzlibrary{arrows.meta}
\usepackage{float}
\definecolor{bodygreen}{RGB}{54,134,122}
\definecolor{normalblue}{RGB}{79,126,185}
\definecolor{projgold}{RGB}{201,142,57}
\definecolor{RED}{rgb}{1,0,0}

\usepackage{hyperref}
\hypersetup{colorlinks,linkcolor={blue}, citecolor={blue},urlcolor={red}}  
\usepackage{enumitem}
\usepackage{etoolbox}
\usepackage{amsrefs}

\newtheorem{thm}{Theorem}[section] 
\newtheorem{lem}{Lemma}[section]  
 
\newtheorem{prop}{Proposition} [section]
 
\newtheorem{defn}{Definition}[section] 
\theoremstyle{definition}

\theoremstyle{remark}

\def\S{\Sigma}

\def\a{\alpha}
\def\b{\beta}

\def\pa{\partial}

\def\a{\alpha}
\def\b{\beta}
\def\g{\gamma}
\def\d{\delta}

\def\s{\sigma}

\def\<{\langle}
\def\>{\rangle}

\def\a{\alpha}
\def\b{\beta}
\def\g{\gamma}
\def\d{\delta}

\def\s{\sigma}

\def\ep{\epsilon}

\def\S{\mathbb{S}}

\def\C{\mathcal{C}}

\def\ll{L'(h/\phi_{t,\delta})}
\def\bpi{\phi_{t,\d}}

{\left\{\begin{array}{@{}l@{}}}{\end{array}\right.}
\patchcmd{\abstract}{\scshape\abstractname}{\textbf{\abstractname}}{}{}
\makeatletter 
\def\@makefnmark{} 
\makeatother

\numberwithin{equation}{section}
\numberwithin{exa}{section}

\makeatletter
\@namedef{subjclassname@2020}{\textup{2020} Mathematics Subject Classification}
\makeatother
\providecommand{\DIFaddtex}[1]{{\color{red}#1}} 
\providecommand{\DIFdeltex}[1]{} 
\providecommand{\DIFdelFL}[1]{} 
\providecommand{\DIFadd}[1]{\texorpdfstring{\DIFaddtex{#1}}{#1}} 

\begin{document}
\title[Prescribed $L_p$ curvature quotient problem]{Weak solutions to the subcritical prescribed $L_p$ curvature quotient problem}

\author[S. Ding]{Shanwei Ding}
\address[S. Ding]{School of Mathematics and Statistics, Huazhong University of Science and
Technology, Wuhan, Hubei, 430074, China}
\email{\href{mailto:dingsw@hust.edu.cn} {dingsw@hust.edu.cn}}

\author[G. Li]{Guanghan Li}
\address[G. Li]{School of Mathematics and Statistics, Wuhan University,
Wuhan, Hubei, 430072, China}
\email{\href{mailto:ghli@whu.edu.cn}  {ghli@whu.edu.cn}}
\author[M. Liu]{Mengliang Liu}
\address[M. Liu]{School of Mathematics and Statistics, Wuhan University,
Wuhan, Hubei, 430072, China}
\email{\href{mailto:liumengliang@whu.edu.cn} {liumengliang@whu.edu.cn}}



\begin{abstract}
We establish the existence of weak solutions to the prescribed $L_{p}$ curvature quotient problem for $0\leq l<k\leq n$ and $1<p<k-l+1$, without assuming that the prescribed function is even. For $l=0$, the prescribed function may be any positive Lipschitz function; for $l>0$, we assume smoothness and an additional convexity condition. The resulting convex body has nonempty interior, and the weak solution is unique when $k=n$. We also characterize the weak limits of the associated curvature measures.\end{abstract}
\maketitle


\section{Introduction}
We study the prescribed $L_p$ curvature quotient problem in $\mathbb{R}^{n+1}$. Given a positive smooth function $f$ on $\mathbb{S}^n$, we seek a closed, smooth, strictly convex hypersurface $\Sigma\subset\mathbb{R}^{n+1}$  enclosing the origin and satisfying
\begin{equation}\label{eq:geometric}
 h(\nu)^{p-1}\frac{H_{k}(\kappa)}{H_{l}(\kappa)}=f(\nu),
\end{equation}
where $p>1$, $0\leq l<k\leq n$, $\nu$ is the outward unit normal of $\Sigma$, $h$ is its support function, and $\kappa=(\kappa_{1},\ldots,\kappa_{n})$ is the vector of its principal curvatures.
Here $H_{i}$ denotes the normalized $i$-th elementary symmetric function, with $H_{0}=1$ (cf.\ Section~\ref{preliminaries}).

Let $g$ and $\nabla$ be the standard round metric and its Levi-Civita connection on $\mathbb{S}^n$, respectively. In terms of the support function, Equation \eqref{eq:geometric} is equivalent to
\begin{equation}\label{eq:support-quotient}
\frac{H_{n-l}(W[h])}{H_{n-k}(W[h])}= f^{-1}h^{p-1},\qquad W[h]=\nabla^{2}h+hg,
\end{equation}
in the class of positive functions satisfying $W[h]>0$. In view of the homogeneity of the curvature quotient, the  cases $1<p<k-l+1$, $p=k-l+1$, and $p>k-l+1$ correspond to the
subcritical, critical, and supercritical ranges, respectively. We shall focus on the subcritical case.

For $p=1$, Equation \eqref{eq:geometric} is the prescribed Weingarten curvature problem in classical differential geometry. When $k=n$ and $l=0$, it reduces to the classical Minkowski problem. The existence, uniqueness, and regularity theory for this problem was developed through the work of Minkowski, Aleksandrov, Lewy, Nirenberg, Pogorelov, Cheng and Yau, and others; see \cite{Min,Alex,Lewy,Nire,POG,CY,CLA,Sch}. For $l=0$ and $1\leq k<n$, Guan and Guan \cite{GG} proved the existence of smooth strictly convex hypersurfaces with prescribed $k$-th mean curvature when the prescribed function is positive and even. Sheng, Trudinger and Wang \cite{STW} treated nonsymmetric data by
introducing an exponential weight into the curvature equation. For general curvature quotients, the existence and convexity of admissible solutions were studied by Guan, Ma and Zhou \cite{GMZ} under additional conditions on the prescribed function. Other results concerning prescribed Weingarten curvatures and related fully nonlinear equations can be found in \cite{CNS4,CNS5,Ger96,Ger97,TW,GLM,GRM}.

When $k=n$ and $p>1$, Equation \eqref{eq:support-quotient} reduces to
$$
 H_{n-l}(W[h])=f^{-1}h^{p-1}.
$$
This is the $L_{p}$ Minkowski problem for $l=0$ and the $L_{p}$ Christoffel--Minkowski problem for $1\leq l<n$. In the subcritical range, the former admits a unique weak solution
for positive data; see \cite{CW,HLYZ}. For the latter, Guan and Xia \cite[Corollary~1.1]{GX} established the existence of a smooth strictly spherically convex solution under the evenness assumption and a convexity condition on the prescribed function. 

When $l=0$ and $1\leq k<n$, Hu and Ivaki \cite{HI} established the existence of an origin-symmetric, strictly convex hypersurface satisfying Equation~\eqref{eq:geometric} for positive even data of sufficient regularity and $1<p<k+1$. Their formulation uses the unnormalized elementary symmetric function $\sigma_k$ and takes the form

$$\tilde{f}h^{p-1}\sigma_{k}(\kappa)=1,$$
where $\tilde{f}=\frac{1}{f\binom{n}{k}}$. A major difficulty in this range is that the maximum principle gives a lower bound for the maximum of $h$ and an upper bound for its
minimum, whereas a uniform $C^0$ estimate requires bounds in the opposite directions. To overcome this difficulty, Hu and Ivaki combined a weighted gradient estimate with a geometric lemma of Chou and Wang \cite{CW00} relating the outer and inner radii of an origin-symmetric convex body to its largest principal radius. In particular, writing $R:=\max_{\S^{n}}h$ and $r:=\min_{\S^{n}}h$, they obtained a bound for $R/r$ and then derived the $C^0$ and $C^2$ estimates.

More recently, Mei, Wang and Weng \cite{MWW} investigated the general quotient problem~\eqref{eq:support-quotient} for $0\leq l<k<n$ and $p>1$. In the critical and supercritical cases, they obtained admissible solutions without the evenness assumption, and established their strict spherical convexity under a convexity condition on $f$.
For $1\leq l<k<n$ and $1<p<k-l+1$, they proved the existence of an even strictly spherically convex solution provided that $f$ is
positive, smooth, even, and satisfies
\begin{equation}\label{eq:structure}
\nabla^{2}f^{\frac{1}{p+k-l-1}}+f^{\frac{1}{p+k-l-1}} g\geq0.
\end{equation}
In the subcritical case, Mei, Wang and Weng extended the weighted gradient estimate of Hu and Ivaki \cite{HI} to Hessian quotients and, following the argument of Guan \cite{G}, derived the non-collapsing estimate $\frac{R}{r}\leq C$ using the evenness of $h$. The resulting a priori estimates, together with a constant rank theorem and  topological degree theory, yield their existence result.

It is natural to ask whether  the evenness assumption can be removed in the subcritical quotient problem. The non-collapsing estimates in \cite{HI,MWW} depend essentially on origin symmetry. Without symmetry, the minimum of the support function may tend to zero even when the limiting convex body has nonempty interior. We therefore consider weak solutions defined in terms of area measures. Let $K$ be a compact convex set in $\mathbb{R}^{n+1}$ containing the origin, with support function $h_{K}$. For $0\leq i\leq n$, let $S_{i}(K,\cdot)$ denote the $i$-th area measure of $K$; in particular, $S_{n}(K,\cdot)$ is the usual surface area measure. If $\partial K$ is smooth and strictly convex, the pushforward of $H_{i}(\kappa)\,dA$ under the Gauss map is precisely $dS_{n-i}(K)$. Thus, by clearing the denominator in \eqref{eq:geometric}, multiplying both sides by the hypersurface area element $dA$, and pushing forward under the Gauss map, we obtain an identity in terms of area measures. Since this formulation involves no division by either $h_K$ or an area measure, it remains well-defined even on the zero set of $h_{K}$.

Our main result is the following.

\begin{thm}\label{thm1}
Let $n\geq 2$, $0\leq l<k\leq n$, and $1<p<k-l+1$. Suppose that $f$ is a positive function on $\mathbb{S}^n$. If $l=0$, assume that $f$ is Lipschitz, whereas if $l\geq 1$, assume that $f$ is smooth and satisfies the structural condition \eqref{eq:structure}. Then there exists a convex body $K\subset\mathbb{R}^{n+1}$ containing the origin and having nonempty interior such that
\begin{equation}\label{eq:weak}
h_{K}^{p-1}\,dS_{n-k}(K)=f\,dS_{n-l}(K) \qquad\rm{on}\ \ \mathbb{S}^n.
\end{equation}
In particular, no evenness assumption on $f$ is required. Moreover, when $k=n$, the weak solution is unique.
\end{thm}

When $k=n$, the weak equation \eqref{eq:weak} reduces to
$$
dS_{n-l}(K)=f^{-1}h_K^{p-1}\,d\omega,
$$
where $d\omega$ is the standard area measure on $\mathbb{S}^n$. In particular, for $l=0$, the existence and uniqueness statement agrees with the classical weak $L_{p}$ Minkowski theory \cite[Theorem~1.4]{HLYZ} and \cite[Theorem C]{CW}, while for $1\leq l<n$, the resulting equation is precisely the weak $L_p$ Christoffel--Minkowski equation studied in \cite{DLWY}. Theorem~\ref{thm1} provides a unified treatment of the entire
family of equations, including the genuine Hessian quotient case $k<n$.

We briefly outline the proof of Theorem~\ref{thm1}. In view of the possible vanishing of the support function, we adopt an approximation approach motivated by the study
of the non-even $L_{p}$ Christoffel--Minkowski problem in \cite{DLWY}. For general curvature quotients, however, the construction of a suitable regularized equation requires additional care. The regularization must distinguish solutions converging to zero from those whose outer radii remain uniformly positive. When $l>0$, it must also preserve the convexity structure of the original equation, since an $(n-l)$-admissible solution need not be strictly spherically convex.

The key to the uniform size estimates is a weighted gradient estimate for the regularized equation, motivated by  \cite{GX,G,HI,MWW}. More precisely, we establish
$$
 h^{2}+|\nabla h|^{2} \leq C R^{2-\gamma}h^\gamma,
$$
for some $\gamma\in(0,\min\{1,\frac{2(p-1)}{k-l}\})$, where $C$ is independent of the regularization parameters. Unlike the arguments in the even setting, we use this estimate to rule out the collapse of the normalized convex bodies, rather than to obtain a uniform positive lower bound for the support function. This non-collapsing property, together with the weak continuity of area measures and the subcritical condition $1<p<k-l+1$, enables us to derive a uniform upper bound for the outer radius. A further application of the maximum principle yields a separation between small and large solutions of the regularized equation.

Another difficulty is to preserve strict spherical convexity along the homotopy. For $l>0$, the particular structure of our regularization, together with the inverse concavity of the Hessian quotient operator, enables us to exclude zero principal radii under condition~\eqref{eq:structure}; see \cite{GM,BG,bis,MWW} for related convexity arguments.
For $l=0$, strict convexity follows  from a positive lower bound for the determinant together with an upper bound for the principal radii. These estimates and the higher-order estimates allow us to apply degree theory \cite{degree1} in the full function space. To compute the degree, we employ the Alexandrov--Fenchel inequality to establish rigidity for the regularized equation with constant data, despite its lack of homogeneity; see \cite{Chern,Simon,LiWan} for related rigidity results. The degree argument then yields regularized solutions with uniformly controlled outer radii, from which we obtain a weak solution by the weak continuity of area measures. Uniqueness for $k=n$ follows from the Alexandrov--Fenchel and H\"older inequalities.

The paper is organized as follows. Section~\ref{preliminaries} recalls basic properties of elementary symmetric functions, Hessian quotients, and area measures. In Section~\ref{estimate}, we construct the regularized equation, derive a priori estimates, and establish strict spherical convexity. In Section~\ref{existence-uniquence}, we compute the degree and complete the proof of Theorem~\ref{thm1}.  Section~\ref{weak limits} characterizes the weak limits of the curvature measures associated with the approximating smooth convex bodies.

Throughout the paper,  $\{e_i\}_{i=1}^n$ denotes a local orthonormal frame on $\S^n$. We write $h_{ij}=\nabla^2h(e_i,e_j)$ and $W_{ij,k}=\nabla_{e_k}W_{ij}$, with analogous notation for higher covariant derivatives. Repeated indices are summed unless otherwise stated. We omit the subscript or superscript $\ep$ whenever no confusion can arise. The constants $C$ and $C_{\ep}$ may change from line to line.

\section{Preliminaries}\label{preliminaries}
We recall the properties of elementary symmetric functions and area measures used below.
\subsection{Elementary symmetric functions and Hessian quotients}

\begin{defn}
     For an $n\times n$ symmetric matrix  $Z=(z_{ij})$, define    
\begin{eqnarray}\label{k-ele}
        \sigma_{k}(Z)=\sigma_{k}(\lambda(Z))=\sum\limits_{1\leq i_{1}<i_{2}<\cdots< i_{k}\leq n}\lambda_{i_{1}}\lambda_{i_{2}}\cdots \lambda_{i_{k}},
    \end{eqnarray}
where $\lambda(Z)=(\lambda_1(Z),\ldots,\lambda_n(Z))$ is the vector of eigenvalues of $Z$. 

\end{defn}

We adopt the conventions $\sigma_0=1$ and $\sigma_k=0$ for $k>n$. The normalized elementary symmetric functions are defined by \begin{eqnarray*}
    H_{k}(\lambda):=\frac{1}{\binom{n}{k}}\s_{k}(\lambda).
\end{eqnarray*}
We write $\sigma_{k}(\lambda\mid i)$ for $\sigma_{k}$ evaluated with $\lambda_{i}=0$, and $\sigma_{k}(\lambda\mid ij)$ for the corresponding expression with $\lambda_{i}=\lambda_{j}=0$. The G{\aa}rding cone is defined by
\begin{eqnarray}\label{2.4}
\Gamma_{k} := \{ \lambda  \in \mathbb{R}^n :\sigma_{i} (\lambda ) > 0,~~\forall 1 \le i \le k\}.
\end{eqnarray} 
By a slight abuse of notation, we write $Z\in\Gamma_{i}$ if $\lambda(Z)\in\Gamma_{i}$. A function $v\in C^2(\mathbb{S}^n)$ is said to be $i$-admissible if $W[v]:=\nabla^{2}v+vg\in\Gamma_{i}$ on $\mathbb S^n$. In particular, $v$ is strictly spherically convex if and only if it is $n$-admissible.
\begin{lem}\label{prop2.1}Let $\lambda=(\lambda_{1},\cdots,\lambda_{n})\in\mathbb{R}^n$ and $k
=1, \ldots, n$. Then
\begin{enumerate}
\item $ \sigma_{k}(\lambda)=\sigma_{k}(\lambda|i)+\lambda_{i}\sigma_{k-1}(\lambda|i),  \quad  \forall 1\leq i \leq n.$
\item $ \sum\limits_{i=1}^{n} {\sigma_{k}(\lambda|i)}=(n-k)\sigma_k(\lambda).$
\item $\sum\limits_{i=1}^{n} {\lambda_{i} \sigma_{k-1}(\lambda|i)}=k\sigma_k(\lambda)$.
\item $\sum\limits_{i=1}^{n} {\lambda_{i}^{2} \sigma_{k-1}(\lambda|i)}=\s_{1}(\lambda)\sigma_{k}(\lambda)-(k+1)\s_{k+1}(\lambda)$.
\end{enumerate}
\end{lem}
For a symmetric matrix $Z$, we similarly write $\sigma_{k}(Z\mid i)$ for the $k$-th elementary symmetric function of the principal submatrix obtained by deleting row and column $i$. The notation $\sigma_{k}(Z\mid ij)$ is defined by deleting rows and columns $i$ and $j$. 
\begin{lem}\label{prop2.2}
Let $Z=(Z_{ij})$ be diagonal and $1\leq k\leq n$. Then
\begin{eqnarray*}
\sigma_{k}^{ij}(Z)= \begin{cases}
\sigma_{k-1} (Z\left| i \right.), &\text{if } i = j, \\
0, &\text{if } i \ne j,
\end{cases}
\end{eqnarray*}
where $\sigma_{k}^{ij}(Z)=\frac{{\partial \sigma_{k}(Z)}} {{\partial Z_{ij} }}$.
\end{lem}
\begin{lem}\label{pro-2.3}
The following three properties hold.
\begin{enumerate}
\item For $\lambda\in\Gamma_k$ and integers $k>l\geq0$, $r>s\geq0$ with $k\geq r$ and $l\geq s$, the generalized Newton--Maclaurin inequality states that 
\begin{eqnarray*} \label{1.2.6}
\left(\frac{H_{k}(\lambda)}{H_{l}(\lambda)}\right)^{\frac{1}{k-l}}\leq \left(\frac{H_{r}(\lambda)}{H_{s}(\lambda)}\right)^{\frac{1}{r-s}}.
\end{eqnarray*}
\item For $0\le l<k\le n$, $\left(\frac{H_{k}(\lambda)}{H_{l}(\lambda)}\right)^{\frac{1}{k-l}}$ is concave on $\Gamma_k$.
\item For $0\leq l<k\leq n$ and $\lambda\in\Gamma_{k}$, set $F(\lambda):=\left(\frac{H_{k}(\lambda)}{H_{l}(\lambda)}\right)^{\frac{1}{k-l}}$. 
If $\lambda_1\geq\cdots\geq\lambda_n$, then 
\begin{eqnarray*}
\frac{\partial F(\lambda)}{\partial \lambda_{1}}\leq \frac{\partial F(\lambda)}{\partial\lambda_{2}}\leq \cdots\leq \frac{\partial F(\lambda)}{\partial\lambda_{n}}.  
\end{eqnarray*}
\end{enumerate}
\end{lem}
For a proof of Lemma \ref{prop2.1} to Lemma \ref{pro-2.3},  one can refer to \cite[Lemma~2.10, Theorem~2.11 and Lemma~1.5]{Spruck}.
\subsection{Support functions and area measures}\label{s2.1} Let $K\subset\mathbb{R}^{n+1}$ be a nonempty compact convex set. The support function of $K$ is defined by
$$
h_{K}(u)=\max_{y\in K}\langle y,u\rangle, \qquad u\in \S^{n}.
$$
Clearly, $0\in K$ if and only if $h_{K}\geq0$. If $h=h_{K}$ is smooth and strictly spherically convex, the boundary
of $K$ can be parametrized by the inverse Gauss map
$$
 X(u)=h(u)u+\nabla h(u),\qquad u\in\mathbb{S}^n.
$$
The eigenvalues of $W[h]$ with respect to $g$ are the principal radii of curvature. Moreover,
$$
 X^{*}(dA)=\det W[h]\,d\omega,
$$
and
\begin{equation}\label{area}
 dS_{i}(K)=H_{i}(W[h])\,d\omega,\qquad
 \nu_\#\big(H_{i}(\kappa)\,dA\big)=dS_{n-i}(K),
\end{equation}
where $\nu:\partial K\to\mathbb{S}^n$ is the Gauss map.

We next recall some commutation identities on the unit sphere. For a covector field $v_s$, the curvature commutation formula gives
$$
[\nabla_{i},\nabla_{j}]v_s=g_{is}v_{j}-g_{js}v_{i}.
$$
Applying this identity to $\nabla h$, we obtain the Codazzi
identity for $W=W[h]$,
\begin{equation}\label{cod1}
 \nabla_{i}W_{js}=\nabla_{j}W_{is}.
\end{equation}
Moreover, in an orthonormal frame, we have
\begin{equation}\label{commu}
 W_{11,ii}-W_{ii,11}=W_{11}-W_{ii}
\end{equation}
for each $i$.

For a general nonempty compact convex set $K$, the area measures $S_{i}(K,\cdot)$, $0\leq i\leq n$, are defined via the local Steiner formula. Let $B$ be the unit ball in
$\mathbb{R}^{n+1}$ and let $p_{K}(x)$ denote the metric projection of $x$ onto $K$. For any Borel set
$E\subset\mathbb{S}^n$ and $t>0$, we have
\begin{equation}\label{steiner}
\left|\left\{x\in(K+tB)\setminus K:\frac{x-p_{K}(x)}{|x-p_{K}(x)|}\in E\right\}\right|=\sum_{i=0}^n\binom{n}{i}\frac{t^{n+1-i}}{n+1-i}\,S_{i}(K,E).
\end{equation}
Here $|\cdot|$ denotes the $(n+1)$-dimensional volume. In particular, $S_{0}(K,\cdot)=d\omega$ and $S_{i}(B,\cdot)=d\omega$ for $0\leq i\leq n$. Moreover, if $K_{a}\to K$ in the Hausdorff metric, then $h_{K_{a}}\to h_{K}$ uniformly on $\mathbb{S}^n$ and
$$
S_{i}(K_{a},\cdot)\rightharpoonup S_{i}(K,\cdot),\qquad 0\leq i\leq n,
$$
in the sense of measures. We refer to \cite{Sch}*{Theorem~4.2.1} and \cite{HS} for more details.

\subsection{Mixed volumes and the Alexandrov--Fenchel inequality}\label{s2.2}
Let $V$ denote mixed volume in $\mathbb{R}^{n+1}$, and write $K[i]$ for $i$ copies of $K$ among its arguments. Define
$$
V_{i}(K):=(n+1)V(K[i],B[n+1-i]),\qquad 0\leq i\leq n+1,
$$
where $B$ is the unit ball. In particular, $V_0(K)=|\mathbb{S}^{n}|$ and $V_{n+1}(K)=(n+1)|K|$. The mixed-volume formula for area measures gives
$$
V_{i+1}(K)=\int_{\mathbb{S}^{n}}h_K\,dS_{i}(K),\qquad 0\leq i\leq n.
$$
For a smooth strictly convex body $K$, we also have
$$
\int_{\mathbb{S}^{n}}H_{i}(W[h_K])\,d\omega=V_{i}(K)=S_{i}(K,\mathbb{S}^{n}),\qquad 0\leq i\leq n,
$$
and
$$
\int_{\mathbb{S}^{n}}h_{K}H_{i}(W[h_K])\,d\omega=V_{i+1}(K),\qquad 0\leq i\leq n.
$$
Thus $V_{i+1}(K)=S_{i+1}(K,\mathbb S^n)$ when $0\leq i<n$. The Alexandrov--Fenchel inequality \cite{Sch}*{Chapter 7} gives 
\begin{equation}\label{AFinequality}
V_{i}^{2}(K)\geq V_{i+1}(K)V_{i-1}(K),\quad 1\leq i\leq n.
\end{equation}

\section{A priori estimates and strict convexity}\label{estimate}
Set $\beta:=(p-1)/(k-l)\in(0,1)$. For $\epsilon>0$, $\delta\in(0,1]$, and $t\in[0,1]$, define
$$
\phi_{t,\delta}:=(1-t)+t(\phi+\delta),\qquad L(s):=s^{-\beta}+\epsilon s^{-(1+\beta)},\quad s>0,
$$
where $\phi=f^{1/(p+k-l-1)}$. Following the approximation scheme  in \cite{DLWY} for the non-even $L_{p}$ Christoffel--Minkowski problem, we consider the regularized equations
\begin{align}\label{reequation}
F(W[h]):=\left(\frac{H_{n-l}(W[h])}{H_{n-k}(W[h])}\right)^{\frac{1}{k-l}}
=\frac{1}{\phi_{t,\delta}L(h/\phi_{t,\delta})}
=\phi_{t,\delta}^{-(1+\beta)}h^\beta\frac{h}{h+\epsilon\phi_{t,\delta}}.
\end{align}
We write
$$
F^{ij}=\frac{\partial F}{\partial W_{ij}},\qquad
F^{ij,rs}=\frac{\partial^{2} F}{\partial W_{ij}\partial W_{rs}},
$$
with the derivatives evaluated at $W[h]$. Throughout this section, $f$ is assumed to be smooth. Set
$$
A_{1}:=\min\left\{1,\min_{\mathbb S^n}\phi\right\},\qquad
A_{2}:=2+\max_{\mathbb{S}^{n}}\phi.
$$
Then
$$
0<A_{1}\leq1\leq A_{2},\qquad A_{1}\leq\phi_{t,\delta}\leq A_{2}
$$
uniformly for $t\in[0,1]$ and $\delta\in(0,1]$. We also set
\begin{equation}\label{sup}
B_{1}:=\sup_{t\in[0,1],\,\delta\in(0,1]}\|\nabla\log\phi_{t,\delta}\|_\infty.
\end{equation}
The constants $A_{1}$, $A_{2}$, and $B_1$ depend only on the positive lower bound, upper bound, and Lipschitz norm of $\phi$.

We first establish a weighted gradient estimate for  \eqref{reequation}. This estimate will be used in Proposition~\ref{nolower} to exclude lower-dimensional limits of the normalized convex bodies. Write $R:=\underset{\S^{n}}{\max}\,h$.

\begin{lem}\label{gradient}
Let $0<\gamma<\min\{1,2(p-1)/(k-l)\}$, and let $h$ be a positive smooth strictly spherically convex solution of \eqref{reequation}. Then
\begin{equation}\label{gradient estimate}
h^{2}+|\nabla h|^{2}\leq C R^{2-\gamma}h^{\gamma},
\end{equation}
where $C>0$ depends only on $k$, $l$, $p$, $\gamma$, and $B_{1}$. In particular, $C$ is independent of  $\epsilon$, $\delta$, and $t$.
\end{lem}
\begin{proof}
Set $\rho^{2}:=h^{2}+|\nabla h|^{2}$ and $\mathcal{L}:=F^{ij}\nabla_{ij}$. The Codazzi identity \eqref{cod1} and the degree-one homogeneity of $F$ give
\begin{align}\label{gra1}
\mathcal{L}(\rho^{2})
&=2F^{ij}W_{ik,j}h_{k}+2F^{ij}W_{ik}h_{kj}\notag\\
&=2\langle\nabla F,\nabla h\rangle+2F^{ij}(W^{2})_{ij}-2hF.
\end{align}
Consider
$$
\mathcal{P}:=\log\rho^{2}-\gamma\log h,
$$
and let $x_0\in\mathbb{S}^{n}$ be a maximum point of $\mathcal{P}$. At $x_{0}$,
\begin{equation}\label{gra2}
0=\nabla_{i}\mathcal{P}=\frac{(\rho^{2})_{i}}{\rho^{2}}-\gamma\frac{h_{i}}{h},
\end{equation}
and hence
\begin{align}\label{gra3}
0\geq\mathcal{L}\mathcal{P}&=\frac{\mathcal L(\rho^2)}{\rho^2}-\frac{F^{ij}(\rho^{2})_{i}(\rho^{2})_{j}}{\rho^{4}}-\gamma\frac{\mathcal{L} h}{h}+\gamma\frac{F^{ij}h_{i} h_{j}}{h^{2}}\notag\\
&=\frac{\mathcal{L}(\rho^{2})}{\rho^{2}}-\gamma\frac{\mathcal{L} h}{h}+\gamma(1-\gamma)\frac{F^{ij}h_{i} h_{j}}{h^{2}}.
\end{align}
Using \eqref{gra1} and $\mathcal{L} h=F-h\sum_{i}F^{ii}$, we obtain
\begin{align}\label{gra4}
0&\geq\frac{2\langle\nabla F,\nabla h\rangle}{\rho^{2}}+\frac{2F^{ij}(W^{2})_{ij}}{\rho^{2}}-\frac{2hF}{\rho^{2}}-\frac{\gamma F}{h}+\gamma\sum_{i}F^{ii}+\gamma(1-\gamma)\frac{F^{ij}h_{i} h_{j}}{h^{2}}\notag\\
&\geq\frac{2\langle\nabla F,\nabla h\rangle}{\rho^{2}}-\frac{2hF}{\rho^{2}}-\frac{\gamma F}{h}.
\end{align}
Thus $2h\langle\nabla\log F,\nabla h\rangle\leq2h^{2}+\gamma\rho^{2}$. On the other hand, differentiating \eqref{reequation} gives
\begin{align*}
2h\langle\nabla\log F,\nabla h\rangle&=2\left(\beta+\frac{\epsilon\phi_{t,\delta}}{h+\epsilon\phi_{t,\delta}}\right)|\nabla h|^{2}\\
&\quad-2h\left(1+\beta+\frac{\epsilon\phi_{t,\delta}}{h+\epsilon\phi_{t,\delta}}\right)\langle\nabla\log\phi_{t,\delta},\nabla h\rangle.
\end{align*}
Since $0<\epsilon\phi_{t,\delta}/(h+\epsilon\phi_{t,\delta})<1$, the Cauchy--Schwarz inequality and \eqref{sup} imply
$$
(2\beta-\gamma)|\nabla h|^{2}\leq(2+\gamma)h^{2}+2(2+\beta)B_{1}h|\nabla h|
$$
at $x_{0}$. Since $2\beta-\gamma>0$, it follows that
$$
\frac{|\nabla h(x_{0})|}{h(x_{0})}\leq C_{1},
$$
where $C_{1}$ depends only on $\beta$, $\gamma$, and $B_{1}$. By the maximality of $\mathcal{P}$,
$$
\frac{\rho^{2}(x)}{h^{\gamma}(x)}\leq\frac{\rho^{2}(x_{0})}{h^{\gamma}(x_{0})}\leq(1+C_{1}^{2})h^{2-\gamma}(x_{0})\leq(1+C_{1}^{2})R^{2-\gamma}.
$$
This proves \eqref{gradient estimate}.
\end{proof}

We now show that Hausdorff limits of the normalized convex bodies $K/R$ have nonempty interior and use this fact to bound $R$ from above.
\begin{prop}\label{nolower}
For each positive smooth strictly spherically convex solution $h$ of \eqref{reequation}, let $K$ be the convex body with support function $h$. Every Hausdorff limit of the normalized  bodies $K/R$ has nonempty interior. Moreover, there exists  $C>0$, depending only on $n$, $k$, $l$, $p$, $A_1$, $A_2$, and $B_1$, such that $R\leq C$. Set
\begin{equation}\label{large-radius}
R_{*}:=\left(\frac{1}{2A_{2}^{1+\beta}}\right)^{\frac{1}{1-\beta}}.
\end{equation}
If $\epsilon A_{2}<R_{*}/2$, then every solution with $R\geq R_{*}/2$ satisfies $R\geq R_{*}$.
\end{prop}
\begin{proof}
Define $v:=h/R$. Lemma~\ref{gradient} gives
$$
v^{2}+|\nabla v|^{2}\leq Cv^{\gamma}.
$$
Consequently,
\begin{equation}\label{no1}
\left|\nabla v^{\frac{2-\gamma}{2}}\right|
=\frac{2-\gamma}{2}v^{-\gamma/2}|\nabla v|\leq C_{2}.
\end{equation}

\noindent\textbf{Step 1: Exclusion of lower-dimensional limits.}
Let $h_{i}$ be any sequence of solutions, let $K_{i}$ be the corresponding convex bodies, and set
$$
R_{i}:=\max_{\mathbb{S}^{n}}h_{i},\qquad v_{i}:=h_{i}/R_{i},\qquad N_{i}:=K_{i}/R_{i}.
$$
Then
$$
0\in N_{i}\subseteq\overline B_{1}(0),\qquad\max_{\mathbb{S}^{n}}v_{i}=1.
$$
By the Blaschke selection theorem \cite[Theorem~1.8.7]{Sch}, a subsequence converges in the Hausdorff metric to a compact convex set $K_{0}$. The corresponding support functions converge uniformly to $v_{0}:=h_{K_{0}}$. Thus
\begin{equation}\label{no2}
\max_{\mathbb{S}^{n}}v_{0}=1,\qquad
\operatorname{Lip}\left(v_{0}^{\frac{2-\gamma}{2}}\right)\leq C_{2}.
\end{equation}
In particular, $K_{0}\neq\{0\}$. Suppose that $K_{0}$ has empty interior. Since $0\in K_{0}$, the linear space $V:=\operatorname{span}K_{0}$ is a proper subspace of $\mathbb R^{n+1}$. Choose a unit vector $w\in V^\perp$ and a nonzero vector $y_{0}\in K_{0}$. Then $v_{0}(w)=0$ and $\langle y_{0},w\rangle=0$. Consider the great circle
$$
u(\theta):=w\cos\theta+\frac{y_{0}}{|y_{0}|}\sin\theta,
$$
as illustrated in Figure~\ref{fig1}.
\begin{figure}[H]
\centering
\begin{tikzpicture}[
    scale=2.5,
    line cap=round,
    line join=round,
    >=Latex
]

\def\thetadeg{37}
\def\ylength{0.88}

\pgfmathsetmacro{\uangle}{90-\thetadeg}
\pgfmathsetmacro{\midangle}{90-\thetadeg/2}

\coordinate (O) at (0,0);
\coordinate (W) at (0,1);
\coordinate (U) at (\uangle:1);
\coordinate (Y) at (\ylength,0);

\coordinate (P) at
    ({\ylength*sin(\thetadeg)*sin(\thetadeg)},
     {\ylength*sin(\thetadeg)*cos(\thetadeg)});

\draw[black!35, densely dashed, line width=0.7pt]
    (155:1) arc[start angle=155,
                end angle=-22,
                radius=1];

\draw[black!50, dashed]
    (-0.85,0) -- (1.12,0);

\draw[black!55, line width=6pt]
    (-0.60,0) -- (1,0);

\node[black, below=5pt]
    at (-0.58,0) {$K_{0}$};

\draw[blue!75!black, line width=1.5pt,
      -{Latex[length=3mm,width=2.5mm]}]
    (O) -- (W);

\node[blue!75!black, above=3pt]
    at (W) {$w$};

\draw[blue!75!black, line width=1.5pt,
      -{Latex[length=3mm,width=2.5mm]}]
    (O) -- (U);

\node[blue!75!black, above right]
    at (U) {$u(\theta)$};

\draw[black, line width=1.1pt]
    (O) -- (Y);

\draw[black!75, dashed, line width=0.8pt]
    (Y) -- (P);

\draw[red!80!black, line width=2.8pt]
    (O) -- (P);

\draw[red!80!black, line width=0.9pt]
    (90:0.37) arc[start angle=90,
                 end angle=\uangle,
                 radius=0.37];

\node[red!80!black]
    at (\midangle:0.46) {$\theta$};

\draw[black!75, line width=0.7pt]
    (0,0.075) -- (-0.075,0.075) -- (-0.075,0);

\draw[black!75, line width=0.7pt]
    (P)
    ++({-0.055*sin(\thetadeg)},
       {-0.055*cos(\thetadeg)})
    -- ++({0.055*cos(\thetadeg)},
          {-0.055*sin(\thetadeg)})
    -- ++({0.055*sin(\thetadeg)},
          {0.055*cos(\thetadeg)});

\node[circle, fill=black, inner sep=1.5pt]
    at (O) {};

\node[below=5pt]
    at (O) {$O$};

\node[circle, fill=black, inner sep=2.5pt]
    at (Y) {};

\node[black, above right]
    at (Y) {$y_{0}$};

\node[circle, fill=red!80!black, inner sep=2pt]
    at (P) {};

\end{tikzpicture}
\caption{A lower-dimensional limit $K_{0}$.}
\label{fig1}
\end{figure}
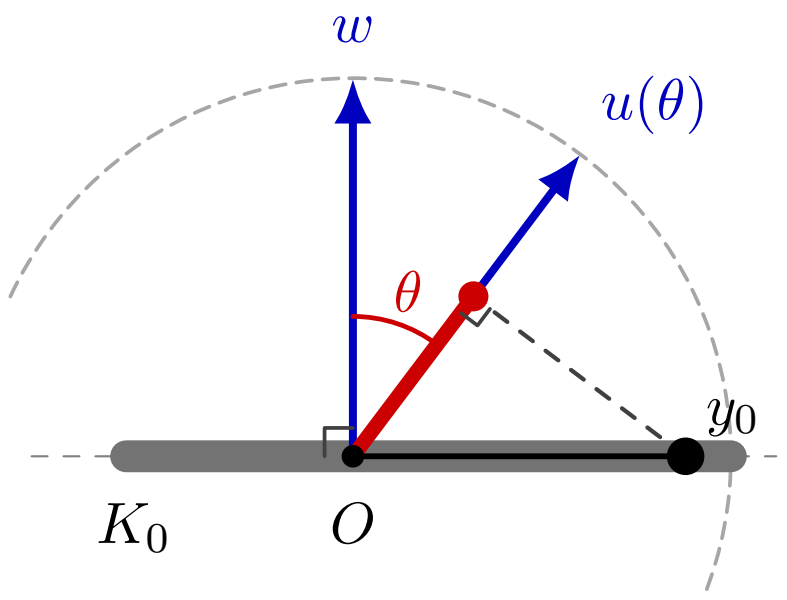
By the definition of the support function, for $\theta\in(0,\pi/2)$,
\begin{equation}\label{no3}
v_0(u(\theta))\geq\langle y_0,u(\theta)\rangle=|y_0|\sin\theta.
\end{equation}
Since $v_0(w)=0$, \eqref{no2} also gives
\begin{equation}\label{no4}
v_0(u(\theta))^{\frac{2-\gamma}{2}}\leq C_2\theta.
\end{equation}
Combining \eqref{no3} and \eqref{no4} and dividing by $\theta$, we obtain
$$
|y_0|\frac{\sin\theta}{\theta}
\leq\frac{v_0(u(\theta))}{\theta}
\leq C_2^{\frac{2}{2-\gamma}}\theta^{\frac{\gamma}{2-\gamma}}.
$$
Letting $\theta\downarrow0$ yields $|y_0|\leq0$, a contradiction.

\noindent \textbf{Step 2: The upper bound for $R$.}
Suppose that $R_i\to\infty$ along a sequence of solutions. By \eqref{area} and  \eqref{reequation},
\begin{align*}
dS_{n-l}(K_{i})
&=\phi_{t_{i},\delta_{i}}^{-(p+k-l-1)}h_{i}^{p-1}
\left(\frac{h_i}{h_i+\epsilon_i\phi_{t_i,\delta_i}}\right)^{k-l}dS_{n-k}(K_{i})\\
&\leq A_{1}^{-(p+k-l-1)}R_i^{p-1}\,dS_{n-k}(K_{i}).
\end{align*}
Integrating and using the homogeneity of area measures, we find
\begin{align}\label{no5}
S_{n-l}(N_{i},\mathbb{S}^{n})
&\leq A_{1}^{-(p+k-l-1)}R_{i}^{p-1-k+l}S_{n-k}(N_{i},\mathbb{S}^{n})\notag\\
&\leq C_{3}R_{i}^{p-1-k+l}\omega(\mathbb{S}^{n}),
\end{align}
where we used $N_{i}\subseteq\overline B_{1}(0)$ and the monotonicity of total area measures. Since $p-1-k+l<0$, weak continuity of area measures implies
$$
S_{n-l}(K_{0},\mathbb{S}^{n})=0.
$$
By Step~1, $K_{0}$ has nonempty interior and hence contains a ball $B_{r}(x_{0})$ for some $r>0$. Monotonicity of mixed volumes, together with translation invariance and homogeneity, gives
$$
0=S_{n-l}(K_{0},\mathbb{S}^{n})
\geq S_{n-l}(\overline B_{r}(x_{0}),\mathbb{S}^n)
=r^{n-l}\omega(\mathbb{S}^{n})>0,
$$
a contradiction.

\noindent \textbf{Step 3: Separation of small and large solutions.}
At a maximum point $u_0$ of $h$, we have $W[h](u_0)\leq Rg$. Ellipticity and $F(Rg)=R$ yield
$$
R\geq\phi_{t,\delta}^{-(1+\beta)}R^\beta
\frac{R}{R+\epsilon\phi_{t,\delta}}.
$$
If $R\geq\epsilon A_2$, the last factor is at least $1/2$, so that
$$
R^{1-\beta}\geq\frac{1}{2A_2^{1+\beta}},\qquad R\geq R_*.
$$
In particular, $R\geq R_*/2$ and $\epsilon A_2<R_*/2$ imply $R\geq R_*$.
 \end{proof}

Motivated by \cite{BKD,bis}, we next establish a full-rank theorem for  \eqref{reequation}.
\begin{thm}\label{constant rank}
Suppose that $l>0$ and that $h$ is a positive smooth solution of \eqref{reequation} with $W[h]\geq0$ and $W[h]\in\Gamma_{n-l}$ on $\mathbb S^n$. If $W[\phi]\geq0$ on $\mathbb S^n$, then $W[h]$ is positive definite everywhere.
\end{thm}
\begin{proof}
Suppose, to the contrary, that $W[h]$ has a null direction at $x_0\in\mathbb S^n$. Choose an orthonormal frame in which $W[h](x_0)$ is diagonal, with $W_{11}(x_0)=0$.

\noindent \textbf{Step 1: Positivity in a null direction.}
We rewrite \eqref{reequation} as 
$$F(W[h])=\frac{1}{\phi_{t,\delta}L(h/\phi_{t,\delta})}=\frac{1}{P(\phi_{t,\d},h)}.$$
By a direct computation, we obtain 
$$\frac{\pa P}{\pa \phi_{t,\delta}}=L(h/\phi_{t,\delta})-\frac{h}{\phi_{t,\d}}\ll,\quad \frac{\pa P}{\pa h}=\ll.$$
Therefore, we can get that
$$\nabla_{i}P=(L-L'\frac{h}{\phi_{t,\d}})(\bpi)_{i}+L'h_{i}$$
and 
$$\nabla_{ij}P=(L-\frac{h}{\phi_{t,\d}}L')(\bpi)_{ij}+L'h_{ij}+\frac{L''}{\bpi}(h_{i}-\frac{h}{\phi_{t,\d}}(\bpi)_{i})(h_{j}-\frac{h}{\phi_{t,\d}}(\bpi)_{j}).$$
In particular, we have that 
\begin{align}\label{co1}
W[P]&=\nabla^{2}P+Pg\notag\\
&=(L-\frac{h}{\phi_{t,\d}}L')W[\bpi]+L'W[h]+\frac{L''}{\bpi}(\nabla h-\frac{h}{\phi_{t,\d}}\nabla \bpi)\otimes(\nabla h-\frac{h}{\phi_{t,\d}}\nabla \bpi).
\end{align}
Observe that 
$$
 W[\bpi]=(1-t+t\delta)g+tW[\phi]\ge(1-t+t\delta)g>0,
$$
and $L>0,L'<0,L''>0$. So by \eqref{co1}, we obtain that $W[P](e_{1},e_{1})>0$.

\noindent \textbf{Step 2: The inverse-concavity inequality.}
Define
$$
T(W[h]):=-\frac{1}{F(W[h])}
=-\left(\frac{H_{n-k}(W[h])}{H_{n-l}(W[h])}\right)^{\frac{1}{k-l}}.
$$
The operator $T$ is smooth and elliptic on $\Gamma_{n-l}$ and is homogeneous of degree $-1$. Equation \eqref{reequation} becomes
\begin{equation}\label{T}
T(W[h])=-P.
\end{equation}
For every positive definite matrix $M$, the identity
$$
H_i(M^{-1})=\frac{H_{n-i}(M)}{H_n(M)}
$$
yields
$$
T(M^{-1})=-\left(\frac{H_k(M)}{H_l(M)}\right)^{\frac{1}{k-l}}.
$$
Thus $M\mapsto T(M^{-1})$ is convex by Lemma~\ref{pro-2.3}. For a positive definite matrix $U$ and a symmetric matrix $E$, set
$$
M(\tau):=U^{-1}-\tau U^{-1}EU^{-1},\qquad N(\tau):=M(\tau)^{-1}.
$$
For sufficiently small $|\tau|$, these matrices are positive definite, and
$$
N'(0)=E,\qquad N''(0)=2EU^{-1}E.
$$
Differentiating the convex function $T(M(\tau)^{-1})$ twice gives
\begin{equation}\label{co5}
D^2T(U)[E,E]+2DT(U)[EU^{-1}E]\geq0.
\end{equation}

 Write $W_{ii}=\lambda_i$, $J=\{p\mid\lambda_p>0\}$, $I=\{q\mid\lambda_q=0\}$ and $E_{ij}=\nabla_{1}W_{ij}$. For an index $i$ and let $\g(s)$ be the geodesic satisfying $\g(0)=x_{0}$ and $\g'(0)=e_{i}$. Parallel transport the orthonormal frame along $\g$. For any $\xi_{0}\in\ker W(x_{0})=\text{span}\{e_{q}: q\in I\}$, let $\xi(s)$ be its parallel translate along $\g$. Then, the function $s\mapsto W_{\g(s)}(\xi(s),\xi(s))$ has a local minimum at $s=0$. This gives 
\begin{align*}
0=\left.\frac{d}{ds}\right|_{s=0}W_{\g(s)}(\xi(t),\xi(t))=(\nabla_{\g'(0)}W)(\xi(0),\xi(0)).
\end{align*}
Since $\xi(0)\in \ker W(x_{0})$ is arbitrary, it follows that
\begin{equation}\label{co2}
 W_{\mu v,i}=0\quad \text{for }\ \  \mu, v\in I. 
 \end{equation}
 Near $x_{0}$ the block $W_{JJ}$ stays positive definite. Then function 
$$W_{11}(\g(s))-W_{1J}(\g(s))(W_{JJ}(\g(s)))^{-1}W_{J1}(\g(s))\geq 0.$$
Differentiating twice and using $W_{1\mu,i}=E_{i\mu}$ and $W_{1J}(0)=0$ gives 
\begin{equation}\label{co3}
W_{11,ii}\geq 2\sum_{s \in J}\frac{W_{1s,i}^{2}}{\lambda_{s}}=2\sum_{s \in J}\frac{E_{is}^{2}}{\lambda_{s}}.
\end{equation}
Differentiating \eqref{T} twice in the $e_{1}$ direction gives
\begin{equation}\label{co4}
T^{ij}W_{ij,11}+D^{2}T(W)[E,E]=-P_{,11}.
\end{equation}
By \eqref{commu}, $W_{11}(x_0)=0$, and the degree $-1$ homogeneity of $T$,
$$
\sum_{i}T^{ii}W_{11,ii}
=-P_{,11}-D^2T(W)[E,E]-\sum_{i}T^{ii}\lambda_{i}
=-W[P]_{11}-D^2T(W)[E,E].
$$
Together with \eqref{co3}, this implies
$$
-W[P]_{11}\geq D^2T(W)[E,E]
+2\sum_i\sum_{s\in J}T^{ii}\frac{E_{is}^{2}}{\lambda_{s}}.
$$
To estimate the right-hand side, apply \eqref{co5} to $U_\eta:=W+\eta\,\mathrm{id}$ and let $\eta\downarrow0$. Since $W\in\Gamma_{n-l}$, the derivatives of $T$ converge to those at $W$; the terms involving $s\in I$ vanish because $E_{is}=0$. Hence
$$
D^2T(W)[E,E]
+2\sum_{i}\sum_{s\in J}T^{ii}\frac{E_{is}^{2}}{\lambda_s}\geq0.
$$
It follows that $W[P]_{11}\leq0$, contradicting Step~1.
\end{proof}

\begin{prop}\label{prop:fixed-parameter}
Fix $\epsilon>0$ and $\alpha\in(0,1)$, and let $\phi=f^{1/(p+k-l-1)}$ be positive and smooth on $\mathbb S^n$. When $l>0$, assume in addition that \eqref{eq:structure}  holds. Every positive smooth strictly spherically convex solution $h$ of \eqref{reequation} satisfies the following estimates.
 \begin{enumerate}
\item There exist positive constants $c_\epsilon$, $C_\epsilon$, and $C_{\epsilon,m}$, independent of $t\in[0,1]$ and $\delta\in(0,1]$, such that
$$
h\geq c_\epsilon,\qquad W[h]\leq C_\epsilon g,\qquad
\|h\|_{C^{m,\alpha}(\mathbb S^n)}\leq C_{\epsilon,m},\quad m=0,1,2,\ldots.
$$
The constants may depend on the corresponding smooth norms of $\phi$.
\item For each fixed $\delta\in(0,1]$,
 \begin{equation}\label{lower}
W[h]\geq c_{\epsilon,\delta}g,
\end{equation}
where $c_{\epsilon,\delta}>0$ is independent of $t$. When $l=0$, this estimate is also uniform in $\delta\in(0,1]$ and requires no convexity assumption on $\phi$.
\end{enumerate}
\end{prop}
\begin{proof}
Assume $h$ attains its minimum value at some point $x_{0}\in\S^{n}$. Then, at $x_{0}$, there holds
$$\nabla h=0,\quad \text{and}\quad \nabla^{2}h\geq 0,$$
taking into account of Eq. \eqref{reequation},
$$h(x_{0})\leq \bpi^{-(1+\b)}(x_{0})h^{\b}(x_{0})\frac{h(x_{0})}{h(x_{0})+\ep\bpi},$$
which implies 
$$h(x_{0})\geq c_{\ep}:=(\ep A_{1}^{2+\b})^{\frac{1}{\b}}.$$
The $C^1$ estimate follows from the convexity of $h$ and Proposition \ref{nolower}. Define 
$$\Psi(x,u): =\frac{1}{\bpi L(u/\bpi)}=\phi_{t,\delta}^{-(1+\b)}u^{\b}\frac{u}{u+\epsilon \phi_{t,\delta}},$$
and we rewrite \eqref{reequation} as
\begin{equation}\label{C2-3}
F(W[h])=\frac{1}{\phi_{t,\delta}L(h/\phi_{t,\delta})}=\Psi(x,h(x)).
\end{equation}
Combining the uniform estimates for $\bpi$ with the $\ep$-dependent lower bound for the support function $h$, a direct calculation yields
\begin{equation}\label{C2-1}
\Psi_{u}=\frac{\pa \Psi}{\pa u}=\frac{\b+\frac{\ep\bpi}{u+\ep\bpi}}{u}\Psi\geq C_{1,\ep},
\end{equation}
for some constant $C_{1,\ep}$ depending on $\ep$, $n$, $k$, $l$, $p$, $A_{1}$, $A_{2}$, and $B_{1}$. Moreover, we obtain 
$$|\Psi_{uu}|+|\nabla_{x}\Psi_{u}|+|\Delta_{x}\Psi|\leq C_{2,\ep}.$$
Hence $C_{2,\ep}$ may also depend on $||\phi||_{C^{2}(\S^{n})}$.
We define the function 
$$\Phi: =\Delta h+nh.$$
Suppose $\Phi$ attains its maximum value at some point $x_{1}\in \S^{n}$. By choosing a local orthonormal frame $\{e_{i}\}_{i=1}^{n}$ around $x_{1}$ such that $W[h]=\nabla^{2}h+hg$ is diagonal, it follows $F^{ij}$ is also diagonal at $x_{1}$. Below we conduct the computation at $x_{1}$. By maximal condition, we have
\begin{equation}\label{C2-2}
0\geq F^{ij}\Phi_{,ij}=\sum_{s=1}^{n}F^{ij}W_{ss,ij}.
\end{equation}
Differentiating Eq. \eqref{C2-3} twice,
\begin{equation}\label{C2-4}
\Delta \Psi=\Delta F=F^{ij}\Delta W_{ij}+\sum_{k}F^{ij,rs}W_{ij,k}W_{rs,k}.
\end{equation}
Combining \eqref{C2-2}, \eqref{C2-3} and \eqref{C2-4}, using the commutator formula on $\S^{n}$ \eqref{commu}, we derive that
\begin{align*}
0&\geq F^{ii}\Phi_{,ii}=F^{ij}(\Delta W_{ii}-nW_{ii}+\Phi)\\
&=\Delta F-\sum_{k}F^{ij,rs}W_{ij,k}W_{rs,k}-nF+\sum_{i=1}^{n}F^{ii}\Phi\\
&\geq \Delta F-nF,
\end{align*}
where the last inequality used the concavity of $F(W[h])$. From \eqref{C2-1} and direct calculations yield 
\begin{align*}
\Delta \Psi&=\Psi_{u}\Delta h+\Psi_{uu}|\nabla h|^{2}+2\langle \nabla_{x}\Psi_{u},\nabla h\rangle+\Delta_{x}\Psi\\
&=\Psi_{u}\Phi-n\Psi_{u}h+\Psi_{uu}|\nabla h|^{2}+2\langle \nabla_{x}\Psi_{u},\nabla h\rangle+\Delta_{x}\Psi\\
&\geq C_{1,\ep}\Phi-CC_{2,\ep}.
\end{align*}
Since $F=\Psi$ is bounded, this yields $\Phi\leq C_\epsilon$ and hence $W[h]\leq C_\epsilon g$.

By applying Newton--Maclaurin inequality from Lemma \ref{pro-2.3} part $(1)$ yields
\begin{equation}\label{C2-6}
F(W[h])^{k-l}
=\frac{H_{n-l}(W[h])}{H_{n-k}(W[h])}
\leq H_{n-l}(W[h])^{\frac{k-l}{n-l}}.
\end{equation}
Thus
\begin{equation}\label{C2-7}
H_{n-l}(W[h])\geq F(W[h])^{n-l}\geq C_{3,\epsilon}>0.
\end{equation}
The upper bound for $W[h]$ and \eqref{C2-7} place its eigenvalues in a compact subset of $\Gamma_{n-l}$. Since $F$ is smooth, elliptic, and concave there, the equation is uniformly elliptic for fixed  $\epsilon$. The Evans--Krylov theorem and Schauder estimates then give the stated higher-order bounds, with constants depending on the corresponding smooth norms of $\phi$.

 When $l=0$, \eqref{C2-7} is a positive lower bound for $\det W[h]$. Together with the upper eigenvalue bound, it gives \eqref{lower} uniformly in $\delta$ .

Fix $\ep>0$ and $\delta\in(0,1]$. Suppose that \eqref{lower} fails. Then there
exist a sequence of homotopy parameters $t_i\in[0,1]$ and a corresponding sequence of smooth strictly convex solutions $h_i$ of \eqref{reequation} such that
$$
W[h_i]>0,\quad\min_{x\in\S^n}\lambda_{\min}(W[h_i](x))\rightarrow 0.
$$
Passing to a subsequence, we may assume that $t_{i}\rightarrow t_{\infty}\in[0,1]$. By the uniform higher-order estimates and the Arzel\`a--Ascoli theorem, after passing to a further subsequence, still denoted by $\{h_{i}\}$, we have
$$
h_i\rightarrow h_\infty
\quad\text{in } C^{4,\a_{0}}(\S^n)
$$
for any $0<\a_{0}<\a$. On the one hand, the limit satisfies $W[h_{\infty}]\geq 0$. By the continuity of $H_{n-l}$ with respect to its matrix argument, it follows from \eqref{C2-7} that
$$
H_{n-l}(W[h_\infty])\geq C_{3,\ep}>0.
$$
On the other hand, by the assumption on the smallest eigenvalue, there exists a sequence of points $x_i\in\S^n$ such that
$$
\lambda_{\min}(W[h_i](x_i))\rightarrow 0.
$$
By the compactness of $\S^n$, passing to a subsequence, we may assume that $x_i\rightarrow x_\infty\in\S^n$. Since $W[h_i]$ converges uniformly to $W[h_\infty]$ and the smallest eigenvalue depends continuously on the matrix entries, we obtain
$$
\lambda_{\min}(W[h_\infty](x_\infty))=0.
$$
Passing to the limit in \eqref{reequation}, we obtain $\phi_{t_{\infty},\delta}\geq (1-t_{\infty}+t_{\infty}\delta)>0$ and the limit $h_{\infty}$ satisfies
$$
F(W[h_\infty])
=\frac1{\phi_{t_{\infty},\delta} L(h_\infty/\phi_{t_{\infty},\delta})}.
$$
In particular, $W[h_{\infty}]\in \Gamma_{n-l}$. This contradicts Theorem \ref{constant rank} and completes the proof.

\end{proof}
We next prove a rigidity lemma for equations whose right-hand side is a strictly increasing function of the support function. This lemma identifies all solutions at the initial point of the homotopy used in the degree argument.

\begin{lem}\label{rigidity}
Let $0\leq l<k\leq n$, and let $G:(0,\infty)\to(0,\infty)$ be  continuous and strictly increasing . Suppose that  $h_K$ is a positive smooth function on $\mathbb S^n$ with $W[h_K]>0$ satisfying
$$
\frac{H_{n-l}(W[h_K])}{H_{n-k}(W[h_K])}=G(h_K)\qquad\rm{on}\ \ \mathbb S^n.
$$
Then $h_K$ is constant.
\end{lem}
\begin{proof}
On the one hand, the Alexandrov--Fenchel inequality \eqref{AFinequality} gives 
$$V_{n-k}(K)V_{n-l+1}(K)-V_{n-k+1}(K)V_{n-l}(K)\leq 0.$$
On the other hand, 
\begin{align*}
&V_{n-k}(K)V_{n-l+1}(K)-V_{n-k+1}(K)V_{n-l}(K)\\
&=\int_{\S^{n}}dS_{n-k}(K,u)\int_{\S^{n}}h_{K}G(h_{K})dS_{n-k}(K,u)-\int_{\S^{n}}h_{K}dS_{n-k}(K,v)\int_{\S^{n}}G(h_{K})dS_{n-k}(K,v)\\
&=\frac{1}{2}\iint_{\mathbb S^n\times\mathbb S^n}(h_{K}(u)-h_{K}(v))\Big(G(h_{K}(u))-G(h_{K}(v))\Big)dS_{n-k}(K,u)dS_{n-k}(K,v),
\end{align*}
for $u,v\in \S^{n}$. By the monotonicity of $G$ and the preceding inequalities, we obtain
$$
V_{n-k}(K)V_{n-l+1}(K)-V_{n-k+1}(K)V_{n-l}(K)=0.
$$
Suppose, for contradiction, that $h_K$ is not constant. Then there exist two points $u_0,v_0\in\S^n$ such that
$$
h_{K}(u_0)>h_{K}(v_{0})\Longleftrightarrow G(h_K(u_{0}))>G(h_{K}(v_{0})).
$$
By the continuity of $h_K$ and $G$, we can choose nonempty open neighborhoods $U$ of $u_0$ and $V$ of $v_0$ such that
$$
h_{K}(u)>h_{K}(v),\quad G(h_{K}(u))>G(h_{K}(v))
$$
for every $(u,v)\in U\times V$. Therefore, we get
\begin{align*}
0&\geq V_{n-k}(K)V_{n-l+1}(K)-V_{n-k+1}(K)V_{n-l}(K)\\
&\geq \frac{1}{2}\iint_{U\times V}(h_{K}(u)-h_{K}(v))\Big(G(h_{K}(u))-G(h_{K}(v))\Big)dS_{n-k}(K,u)dS_{n-k}(K,v)>0,
\end{align*}
a contradiction.
\end{proof}
\section{Solution of the prescribed curvature problem}\label{existence-uniquence}
We  combine degree theory with  Lemma~\ref{rigidity} to construct smooth strictly convex solutions of \eqref{reequation}. The separation estimate in Proposition~\ref{nolower} ensures that these solutions have an outer radius bounded away from zero.

\begin{prop}\label{degree}
Under the assumptions of Proposition~\ref{prop:fixed-parameter}, there exist positive constants $\epsilon_0$, $R_*$, and $C$, depending only on $n$, $k$, $l$, $p$, $A_{1}$, $A_{2}$, and $B_{1}$, such that for every $\delta\in(0,1]$ and $\epsilon\in(0,\epsilon_0)$, Equation \eqref{reequation} with $t=1$ admits a positive smooth strictly convex solution $h_{\ep}$ satisfying
\begin{equation}\label{max-h}
R_{*}\leq\max_{\S^{n}}h_{\ep}\leq C.
\end{equation}
Here $R_*$ is given by \eqref{large-radius}.
\end{prop}
\begin{proof}
Recall that $\beta :=\frac{p-1}{k-l}$. For fixed $\ep>0$ put 
$$\mathcal{T}_{t,\ep}(h)=F(W[h])-\Big(\bpi L(\frac{h}{\bpi})\Big)^{-1}.$$
At $t=0$, $\phi_{0,\d}=1$, $\mathcal{T}_{0,\ep}(h)=F(W[h])-\frac{h^{1+\b}}{h+\ep}$. The function $c\mapsto(c^{1+\beta}/(c+\epsilon))^{k-l}$ is strictly increasing. Thus Lemma~\ref{rigidity} implies that every positive strictly convex solution at $t=0$ is a constant $c>0$ satisfying
$$
c^{\b}-c=\ep.
$$

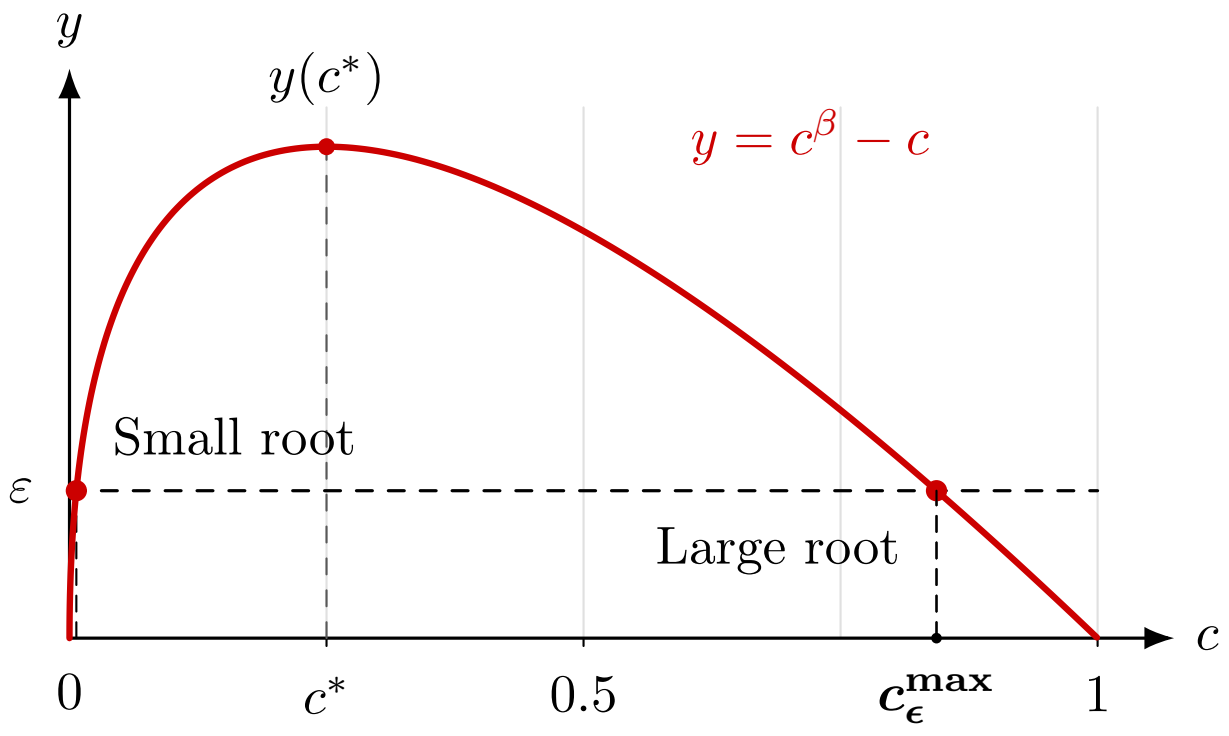
\begin{figure}[H]
\centering
\begin{tikzpicture}[
    x=6.8cm,
    y=13cm,
    >=Latex,
    line cap=round,
    line join=round,
    every node/.style={font=\small}
]

\def\epsvalue{0.075}

\pgfmathsetmacro{\rootleft}
    {((1-sqrt(1-4*\epsvalue))/2)^2}
\pgfmathsetmacro{\rootright}
    {((1+sqrt(1-4*\epsvalue))/2)^2}

\foreach \xx in {0.25,0.5,0.75,1}{
    \draw[black!12,thin]
        (\xx,0) -- (\xx,0.27);
}

\draw[->,black,semithick]
    (0,0) -- (1.075,0) node[right] {$c$};

\draw[->,black,semithick]
    (0,0) -- (0,0.29) node[above] {$y$};

\node[below=3pt] at (0,0) {$0$};

\foreach \xx/\xlabel in {0.25/c^{*},0.5/0.5,1/1}{
    \draw[black,thin]
        (\xx,0) -- ++(0,-0.004)
        node[below=2pt] {$\xlabel$};
}

\draw[black!65,dashed,thin]
    (0.25,0) -- (0.25,0.25);

\draw[black,densely dashed,thin]
    (\rootleft,0) -- (\rootleft,\epsvalue);

\draw[black,densely dashed,thin]
    (\rootright,0) -- (\rootright,\epsvalue);

\draw[black,dashed,semithick]
    (0,\epsvalue) -- (1,\epsvalue);

\node[left=3pt] at (0,\epsvalue)
    {$\varepsilon$};

\draw[red!80!black,line width=1.2pt]
    plot[domain=0:1,samples=180,variable=\sval]
    ({\sval*\sval},{\sval-\sval*\sval});

\fill[red!80!black]
    (0.25,0.25) circle (1.6pt);

\node[above=4pt] at (0.25,0.25)
    {$y(c^{*})$};

\fill[red!80!black]
    (\rootleft,\epsvalue) circle (2pt);

\fill[red!80!black]
    (\rootright,\epsvalue) circle (2pt);

\node[above right=3pt]
    at (\rootleft,\epsvalue) {Small root};

\node[below left=3pt]
    at (\rootright,\epsvalue) {Large root};

\node[red!80!black] at (0.72,0.255)
    {$y=c^\beta-c$};
    \draw[black,densely dashed,thin]
    (\rootright,0) -- (\rootright,\epsvalue);

\fill[black] (\rootright,0) circle (1pt);

\node[below=3pt] at (\rootright,0)  {$\bm{c_{\ep}^{\max}}$};

\end{tikzpicture}

\caption{The two positive roots of $c^{\beta}-c=\epsilon$.}
\label{fig2}
\end{figure}
The function $c\mapsto c^{\beta}-c$ vanishes at $c=0$ and $c=1$ and attains its maximum at a unique point $c^{*}$ in $(0,1)$, see Figure~\ref{fig2}. Since $0<\frac{R_{*}}{2}<1$, we can choose $\ep_{0}=\min\{\frac{R_{*}}{2A_{2}},(\frac{R_{*}}{2})^{\b}-\frac{R_{*}}{2}\}$ so that the equation $c^\beta-c=\epsilon$ admits exactly one root $c_{\epsilon}^{\max}>\frac{R_{*}}{2}$, with $c_\epsilon^{\max}\to 1$ as $\epsilon\to 0^+$. Thus the linearized operator of $\mathcal{T}_{0,\ep}$ at $h\equiv c_\epsilon^{\max}$ is 
$$
\mathcal{L}_{0}v=\frac{1}{n}\Delta v+\Big(1-\frac{p-1}{k-l}-\frac{\ep}{\ep+c_{\ep}^{\max}}\Big)v.
$$
By using $(c_{\ep}^{\max})^{\b}=c_{\ep}^{\max}+\ep$ and $y'(c_{\ep}^{\max})<0$, we obtain that
$$
0<\frac{c_{\ep}^{\max}}{c_{\ep}^{\max}+\ep}-\beta<1.
$$
For the fixed parameters $\epsilon$ and $\delta$, let $c_\epsilon$ and $c_{\epsilon,\delta}$ be the uniform lower bounds from Proposition~\ref{prop:fixed-parameter}. Fix $\theta\in(0,1)$ and choose $\hat N$ larger than the corresponding uniform $C^{4,\theta}$ bound. Define the bounded open subset of $C^{4,\theta}(\mathbb{S}^n)$
\begin{equation}
\mathcal{O}_{\ep}=\left\{h:h>\frac{c_{\ep}}{2},\quad W[h]>\frac{c_{\epsilon,\delta}}2g,\quad
\max_{\mathbb{S}^{n}}h>\frac{R_*}{2},\quad \|h\|_{C^{4,\theta}}<\hat N\right\}.
\end{equation}
The dependence of $\mathcal{O}_{\ep}$ on the fixed parameter $\delta$ is suppressed in the notation. Proposition~\ref{prop:fixed-parameter}, together with the separation estimate in Proposition~\ref{nolower} and the choice $\ep A_{2}<R_{*}/2$, gives
$$
\mathcal T_{t,\ep}(h)\neq0\qquad\text{for all }(h,t)\in\partial\mathcal{O}_{\ep}\times[0,1].
$$
The positive lower bound for $W[h]$ and the $C^{4,\theta}$ bound ensure uniform ellipticity on this domain. The homotopy invariance of the degree in \cite{degree1} therefore yields
$$
\deg(\mathcal{T}_{0,\ep},\mathcal{O}_{\ep},0)
=\deg(\mathcal{T}_{1,\ep},\mathcal{O}_{\ep},0).
$$
At $t=0$, the only zero in $\mathcal{O}_{\ep}$ is $h\equiv c_{\ep}^{\max}$. The eigenvalues of $-\Delta$ on $\mathbb{S}^{n}$ are $\ell(\ell+n-1)$, $\ell=0,1,2,\ldots$. Consequently, $0<\frac{c_{\ep}^{\max}}{c_{\ep}^{\max}+{\ep}}-\beta<1$ implies that $\mathcal{L}_{0}$ is invertible and has exactly one positive eigenvalue, of multiplicity one. The local degree formula gives
$$
\deg(\mathcal{T}_{0,\ep},\mathcal{O}_{\ep},0)
=\deg(\mathcal{T}_{1,\ep},\mathcal{O}_\ep,0)=-1\neq0.
$$
Hence there exists a positive strictly convex solution $h_{\ep}\in\mathcal{O}_{\ep}$ such that $\mathcal{T}_{1,\ep}(h_{\ep})=0$; equivalently, 
\begin{equation}\label{ep}
F(W[h_{\ep}])=\frac{1}{(\phi+\d)L(\frac{h_{\ep}}{\phi+\d})}=(\phi+\d)^{\frac{-(p+k-1-l)}{k-l}}h_{\ep}^{\frac{p-1}{k-l}}\frac{h_{\ep}}{h_{\ep}+\epsilon(\phi+\d)}.
\end{equation}
The separation estimate in Proposition~\ref{nolower} improves $\max h_{\ep}>R_{*}/2$ to $\max h_{\ep}\geq R_{*}$, proving \eqref{max-h}. Smoothness follows from Proposition~\ref{prop:fixed-parameter}.
\end{proof}

We can now prove Theorem~\ref{thm1}.

 \begin{proof}[Proof of Theorem~\ref{thm1}] Recall that $\phi=f^{1/(k-l+p-1)}$. If $\phi$ is smooth, we take $\phi_{i}=\phi$. Otherwise, in the case $l=0$, by a standard smooth approximation argument, there exists a sequence of positive smooth functions $\phi_{i}$ on $\S^{n}$
such that
$$
\phi_{i}\geq \phi,\qquad \phi_{i}\to \phi\quad\text{uniformly on }\S^{n},
$$
and
$$
\text{Lip}(\phi_{i})\leq \text{Lip}(\phi).
$$
Consequently, the $\phi_{i}$ are uniformly bounded away from zero and uniformly bounded from above. When $l\geq1$, the structural condition \eqref{eq:structure} is preserved since $\phi_{i}=\phi$.

Since the functions $\phi_{i}$ have uniform positive lower bounds, upper bounds, and Lipschitz bounds, the constants $A_{1}$, $A_{2}$, and $B_{1}$ can be chosen independently of $i$. Consequently, the constants $R_*$, $C$, and $\epsilon_0>0$ in Proposition~\ref{degree} can be chosen independently of both $i$ and $\delta$. Choose two sequences of positive numbers $\delta_i\downarrow0$ and $\epsilon_i\downarrow0$ with $\delta_{i}\leq1$ and $\ep_{i}<\ep_{0}$. By Proposition~\ref{degree}, for each $i$ there exists a smooth solution $h_{\ep_{i},\d_{i}}>0$ with $W[h_{\ep_{i},\d_{i}}]>0$ of the regularized
equation
\begin{equation}\label{epi}
F(W[h_{\ep_{i},\d_{i}}])=(\phi_{i}+\delta_{i})^{-(1+\beta)}h_{\ep_{i},\d_{i}}^\beta\frac{h_{\ep_{i},\d_{i}}}{h_{\ep_{i},\d_{i}}+\ep_{i}(\phi_{i}+\delta_{i})}\quad\text{on }\mathbb S^n.
\end{equation}
For notational simplicity, we set $h_{i}:=h_{\ep_{i},\d_{i}}$ throughout the remainder of the paper. Let $K_{i}:=K_{\ep_{i},\d_{i}}$ be the smooth strictly convex body with support function $h_{i}$. Denoting $R_{i}=\underset{\S^{n}}{\max}\,h_{i}$, we have
$$
R_{*}\leq R_{i}\leq C,
$$
where $R_*>0$ and $C>0$ are independent of $i$.

Since $h_{i}>0$, the origin lies in the interior of $K_{i}$.
Moreover, the uniform upper bound for $R_{i}$ implies that
$$
K_{i}\subseteq\overline B_{C}(0).
$$
By the Blaschke selection theorem, after passing to a subsequence, still denoted by $K_{i}$, there exists a nonempty compact convex set $K\subset\mathbb{R}^{n+1}$ such that
$$
K_{i}\xrightarrow{d_{H}}K.
$$
Since Hausdorff convergence of compact convex sets is
equivalent to uniform convergence of their support functions,
we obtain
$$
h_{i}\longrightarrow h:=h_{K}\quad\text{uniformly on }\mathbb{S}^n.
$$
In particular, $h\geq0$, and hence $0\in K$. Furthermore, the uniform convergence implies that
$$
R_{i}=\max_{\mathbb{S}^{n}}h_{i}\longrightarrow R:=\max_{\mathbb{S}^{n}}h,
$$
where $R_{*}\leq R\leq C$. Proposition~\ref{nolower} applied to $K_{i}/R_{i}$ shows that $K/R$ has nonempty interior. Moreover, $h^{1-\frac{\g}{2}}$ is Lipschitz. 

By \eqref{epi} and the representation of area measures in terms of principal radii, we have the following identity of measures on $\mathbb{S}^{n}$:
\begin{equation}\label{approx}
dS_{n-l}(K_{i})=(\phi_{i}+\delta_{i})^{-(k-l+p-1)}h_{i}^{p-1}\left(\frac{h_{i}}{h_{i}+\ep_{i}(\phi_{i}+\d_{i})}\right)^{k-l}dS_{n-k}(K_{i}).
\end{equation}
Define the auxiliary function $\mathcal{Q}:[0,\infty)^2\to[0,\infty)$ by
\begin{align}
\mathcal{Q}(s,r)=
\begin{cases}
\displaystyle
s^{p-1}\left(\frac{s}{s+r}\right)^{k-l},
& s+r>0,\\[6pt]
0, & (s,r)=(0,0).
\end{cases}
\end{align}
Since $p>1$ and $0\leq\mathcal{Q}(s,r)\leq s^{p-1}$, the function $\mathcal Q$ is continuous at $(0,0)$ and hence on $[0,\infty)^2$.
In particular,
$$
\mathcal{Q}(s,0)=s^{p-1}\quad\text{for all }s\geq0.
$$
Recalling that
$$
(\phi_{i}+\d_{i})\longrightarrow \phi=f^{1/(k-l+p-1)},\qquad h_{i}\longrightarrow h
$$
uniformly on $\mathbb{S}^{n}$, and $\ep_{i}(\phi_{i}+\d_{i})\to0$ uniformly, it follows from the uniform continuity of $\mathcal{Q}$ on compact subsets of
$[0,\infty)^2$ that
$$
(\phi_{i}+\d_{i})^{-(k-l+p-1)}\mathcal{Q}(h_{i},\ep_{i}(\phi_{i}+\d_{i}))\longrightarrow f^{-1}h^{p-1}
$$
uniformly on $\mathbb{S}^n$.

On the other hand, by the weak continuity of area
measures with respect to Hausdorff convergence, we have
$$
S_{j}(K_{i},\cdot)\rightharpoonup S_{j}(K,\cdot),\qquad 0\leq j\leq n.$$
The total masses of the weakly convergent area measures are uniformly bounded. Combining their weak convergence with the uniform convergence of the coefficients in \eqref{approx}, we obtain , for every
$\varphi\in C(\mathbb S^n)$,
\begin{align*}
\int_{\mathbb{S}^{n}}\varphi f\,dS_{n-l}(K)&=\lim_{i\to\infty}\int_{\mathbb S^n}\varphi f\,dS_{n-l}(K_{i})\\
&=\lim_{i\to\infty}\int_{\mathbb{S}^{n}}\varphi f(\phi_{i}+\d_{i})^{-(k-l+p-1)}\mathcal{Q}(h_i,\epsilon_{i}(\phi_{i}+\d_{i}))\,dS_{n-k}(K_{i})\\
&=\int_{\mathbb{S}^{n}}\varphi h^{p-1}\,dS_{n-k}(K).
\end{align*}
Consequently,
$$
h^{p-1}\,dS_{n-k}(K)=f\,dS_{n-l}(K)
$$
as finite Borel measures on $\mathbb S^n$. Thus $K$ satisfies \eqref{eq:weak}, which establishes the existence of a weak solution.

It remains to establish uniqueness when $k=n$. Let $K$ and $L$ be two convex bodies with nonempty interiors, each containing the origin and satisfying \eqref{eq:weak}. Since $k=n$ and $dS_0=d\omega$, the weak equation
\eqref{eq:weak} reduces to
$$
dS_{n-l}(K)=h_{K}^{p-1}f^{-1}d\omega,\qquad dS_{n-l}(L)=h_{L}^{p-1}f^{-1}d\omega.
$$
For each integer $0\leq s\leq n-l+1$, define
$$
\tilde{V}_{s}:=(n+1)V(K[n-l+1-s],L[s],B[l]).
$$
These mixed volumes are strictly positive because $K$ and $L$ have nonempty interiors. The mixed area formula and the weak equations give
\begin{align*}
\tilde{V}_{0}&=\int_{\mathbb{S}^{n}}h_{K}\,dS_{n-l}(K)=\int_{\mathbb{S}^{n}}h_{K}^{p}f^{-1}\,d\omega,\\
\tilde{V}_{1}&=\int_{\mathbb{S}^{n}}h_{L}\,dS_{n-l}(K)=\int_{\mathbb{S}^{n}}h_{L}h_{K}^{p-1}f^{-1}\,d\omega,\\
\tilde{V}_{n-l+1}&=\int_{\mathbb{S}^{n}}h_{L}\,dS_{n-l}(L)=\int_{\mathbb{S}^{n}}h_{L}^{p}f^{-1}\,d\omega.
\end{align*}
On the other hand, the Alexandrov--Fenchel inequality implies that
$$
\tilde{V}_{s}^{2}\geq \tilde{V}_{s-1}\tilde{V}_{s+1},\qquad 1\leq s\leq n-l.
$$
Consequently,
$$
\frac{\tilde{V}_{n-l+1}}{\tilde{V}_{n-l}}\leq\frac{\tilde{V}_{n-l}}{\tilde{V}_{n-l-1}}\leq\cdots\leq\frac{\tilde{V}_{1}}{\tilde{V}_{0}}.
$$
Multiplying these ratio inequalities yields
$$\frac{\tilde{V}_{n-l+1}}{\tilde{V}_{0}}=\prod_{s=1}^{n-l+1}\frac{\tilde{V}_{s}}{\tilde{V}_{s-1}}\leq\left(\frac{\tilde{V}_{1}}{\tilde{V}_{0}}\right)^{n-l+1},
$$
equivalently,
\begin{equation}\label{un1}
\tilde{V}_{1}\geq\tilde{V}_{0}^{\frac{n-l}{n-l+1}}\tilde{V}_{n-l+1}^{\frac{1}{n-l+1}}.
\end{equation}
Furthermore, applying H\"older's inequality, we obtain
\begin{align}\label{un2}
\tilde{V}_{1}&=\int_{\mathbb{S}^{n}}h_{L}h_{K}^{p-1}f^{-1}\,d\omega\notag\\
&\leq\left(\int_{\mathbb{S}^{n}}h_{K}^{p}f^{-1}\,d\omega\right)^{\frac{p-1}{p}}\left(\int_{\mathbb{S}^{n}}h_{L}^{p}f^{-1}\,d\omega\right)^{\frac{1}{p}}\notag\\
&=\tilde{V}_{0}^{\frac{p-1}{p}}\tilde{V}_{n-l+1}^{\frac{1}{p}}.
\end{align}
Combining the preceding two inequalities gives
$$
\tilde{V}_{0}^{\frac{n-l}{n-l+1}}\tilde{V}_{n-l+1}^{\frac{1}{n-l+1}}\leq \tilde{V}_{0}^{\frac{p-1}{p}}\tilde{V}_{n-l+1}^{\frac{1}{p}},
$$
which can be rewritten as
$$
\left(\frac{\tilde{V}_{0}}{\tilde{V}_{n-l+1}}\right)^{\frac{n-l+1-p}{p(n-l+1)}}\leq1.
$$
Since $1<p<n-l+1$, the exponent is strictly positive, and hence
$$
\tilde{V}_0\leq \tilde{V}_{n-l+1}.
$$
Interchanging the roles of $K$ and $L$ in the preceding argument yields the reverse inequality. Therefore, we have $\tilde{V}_{0}=\tilde{V}_{n-l+1}$. Combining \eqref{un1} and \eqref{un2}, we conclude that $\tilde{V}_{1}=\tilde{V}_{0}$.
The equality condition in H\"older's inequality,  applied with respect to the positive measure $f^{-1}d\omega$, remains valid when the support functions vanish. It yields a constant $c>0$ such that
$$
h_{K}^{p}=ch_{L}^{p} \quad\text{a.e. on }\S^{n}.
$$
Since
$$
\int_{\S^{n}}h_{K}^{p}f^{-1}\,d\omega=\int_{\S^{n}}h_{L}^{p}f^{-1}\,d\omega>0,
$$
we have $c=1$. Finally, since $h_{K}$ and $h_{L}$ are nonnegative continuous functions and $\omega$ has full support on $\S^{n}$, we conclude that $h_{K}=h_{L}$ everywhere on $\mathbb{S}^{n}$. This completes the proof of uniqueness.
\end{proof}

\section{Weak limits with respect to hypersurface area}\label{weak limits}
We now study the weak limits of the curvature measures associated with the smooth strictly convex approximations constructed in the proof of Theorem~\ref{thm1}. The weak equation~\eqref{eq:weak} involves multiplication by $h_{K}^{p-1}$ and is therefore well defined even where $h_{K}=0$. Dividing by this factor requires additional care. The following proposition identifies the resulting measures and distinguishes the cases $k<n$ and $k=n$.

\begin{prop}\label{diff}
Let $K_{i}$ be the smooth strictly convex bodies obtain from \eqref{epi} in the proof of Theorem \ref{thm1}, and suppose that $K_{i}\rightarrow K$ in the Hausdorff metric.
Denote their support functions by $h_i$ and $h$ , respectively. Let $\nu_{i}$, $\kappa_{i}$, and $dA_{i}$ denote the Gauss map, the principal curvatures, and the area element of $\partial K_{i}$, respectively. Define
\begin{align*}
Z=\{u\in\mathbb{S}^{n}:h(u)=0\},\qquad
w(u)=\begin{cases}
f(u)h(u)^{1-p},&u\in\mathbb S^n\setminus Z,\\
0,&u\in Z.
\end{cases}
\end{align*}
Then the following assertions hold, where functions defined on $\mathbb S^n$ are pulled back to $\partial K_i$ by $\nu_i$ in the pushforward expressions.
\begin{enumerate}
\item If $k<n$, then
\begin{align*}
(\nu_{i})_\#(H_{k}(\kappa_{i})\,dA_{i}),\quad (\nu_i)_\#(fh_{i}^{1-p}H_{l}(\kappa_{i})\,dA_{i}) \ \rightharpoonup\ dS_{n-k}(K) =w\,dS_{n-l}(K).
\end{align*}
\item If $k=n$, then
$$(\nu_{i})_\#(H_{n}(\kappa_{i})\,dA_{i})=d\omega,$$
and 
\begin{equation}\label{di}
(\nu_{i})_\#(fh_{i}^{1-p}H_l(\kappa_{i})\,dA_{i})\rightharpoonup\mathbf{1}_{\{h>0\}}\,d\omega.
\end{equation}
\end{enumerate}
\end{prop}

\begin{proof}
For convenience, we write
$$
\mu_{i}=(\nu_{i})_\#\big(H_{k}(\kappa_{i})\,dA_{i}\big),\qquad
\widetilde\mu_{i}=(\nu_{i})_\#\big(fh_{i}^{1-p}H_{l}(\kappa_{i})\,dA_{i}\big).
$$
The representation of area measures in terms of principal curvatures gives
$$
\mu_{i}=dS_{n-k}(K_{i}),\qquad
\widetilde\mu_{i}=fh_{i}^{1-p}\,dS_{n-l}(K_{i}).
$$
It follows from \eqref{approx} that,
\begin{equation}\label{h1}
\widetilde\mu_{i}=\mathcal{C}_{i}\mu_{i},
\end{equation}
where
$$
\mathcal{C}_{i}=\frac{f}{(\phi_{i}+\delta_{i})^{k-l+p-1}}
\left(\frac{h_i}{h_{i}+\epsilon_{i}(\phi_{i}+\delta_{i})}\right)^{k-l}.
$$
Since $\phi_{i}+\delta_{i}\geq\phi$ and $\phi^{k-l+p-1}=f$, we have $0\leq\mathcal C_{i}\leq1$. Moreover, the uniform convergences $\phi_{i}+\delta_{i}\to\phi$ and $h_{i}\to h$, together with $\ep_{i}\to0$, imply that
\begin{equation}\label{h3}
\mathcal{C}_{i}\to1\quad\text{locally uniformly on }\{h>0\}.
\end{equation}

\noindent \textbf{Case 1: $k<n$.}
We first prove that
\begin{equation}\label{h2}
S_{j}(K,Z)=0,\qquad 1\leq j\leq n.
\end{equation}
Recall that $h^{1-\gamma/2}$ is Lipschitz by the proof of Proposition~\ref{nolower} . Fix $u\in Z$. Since $0\in K$ and $h(u)=0$, the support face of $K$ with outer normal $u$ contains the origin. Suppose that it also contains a point $y\neq0$. Then $\langle y,u\rangle=0$, so
$$
u_\theta=u\cos\theta+\frac{y}{|y|}\sin\theta,\qquad 0<\theta<\frac\pi2.
$$
By the definition of the support function,
$$
h(u_\theta)\geq\langle y,u_\theta\rangle=|y|\sin\theta.
$$
On the other hand, the Lipschitz continuity of $h^{1-\frac{\g}{2}}$ and the fact that $h(u)=0$ imply that
$$
h^{1-\frac{\g}{2}}(u_\theta)\leq C\theta.
$$
Combining these inequalities gives $|y|\sin\theta\leq C\theta^{\frac{2}{2-\g}}$. Since $\frac{2}{2-\g}>1$, dividing by $\theta$ and letting $\theta\downarrow0$ yields a contradiction. Therefore, the support face of $K$ with outer normal $u$ consists only of the origin.

For $t>0$, let $M_{t}(K,Z)$ be the set of points in $(K+tB)\setminus K$ whose nearest-point normals belong to $Z$.  The preceding observation shows that every point of $M_t(K,Z)$ has metric projection equal to the origin. Conversely, if $u\in Z$ and $0<r\leq t$, then $\langle x,u\rangle\leq0$ for all $x\in K$, and hence the metric projection of $ru$ onto $K$ is the origin. Therefore,
$$
M_{t}(K,Z)=\{ru:u\in Z,\ 0<r\leq t\};
$$
see Figure~\ref{fig3}.

\begin{figure}[H]
\centering
 \begin{tikzpicture}[
    scale=1.5,
    line cap=round,
    line join=round,
    every node/.style={
        font=\small,
        text=blue!75!black
    }
]

\def\layerRadius{2.0}
\def\pointRadius{1.2}
\pgfmathsetmacro{\tangentHeight}{0.8*tan(40)}

\coordinate (O) at (0,0);
\coordinate (P) at (180:\pointRadius);
\coordinate (T) at (180:\layerRadius);

\fill[red!10]
    (O) -- (130:\layerRadius)
    arc[start angle=130,
        end angle=230,
        radius=\layerRadius]
    -- cycle;

\draw[red!80!black, line width=0.9pt]
    (130:\layerRadius)
    arc[start angle=130,
        end angle=230,
        radius=\layerRadius];

\foreach \ang in {150,180,210}{
    \draw[red!45, line width=0.5pt]
        (O) -- (\ang:\layerRadius);
}

\filldraw[
    fill=blue!6,
    draw=blue!75!black,
    line width=1pt
]
    (O)
    .. controls (0.8,\tangentHeight)
        and (1.50,1.16) .. (2,1.16)
    .. controls (2.66,1.16)
        and (3.15,0.65) .. (3.15,0)
    .. controls (3.15,-0.65)
        and (2.66,-1.16) .. (2,-1.16)
    .. controls (1.50,-1.16)
        and (0.8,-\tangentHeight) .. (O)
    -- cycle;

\draw[black!75, dashed, line width=0.8pt]
    (130:2.4) -- (310:2.5);

\draw[black!75, dashed, line width=0.8pt]
    (230:2.4) -- (50:2.5);

\draw[red!80!black, line width=0.8pt]
    (O) -- (P);

\fill[black] (O) circle (1.6pt);
\fill[red!80!black] (P) circle (1.9pt);

\node[above right=1pt] at (O) {$O$};
\node[above=3pt] at (P) {$ru$};
\node[below=3pt] at (-0.6,0) {$r$};
\node[left=3pt] at (T) {$t$};

\node[font=\large] at (2,0) {$K$};
\node[font=\large,text=red] at (205:1.65) {$M_t(K,Z)$};

\end{tikzpicture}
\caption{The outer parallel layer $M_{t}(K,Z)$ associated
with the zero set $Z=\{h=0\}$.}
\label{fig3}
\end{figure}
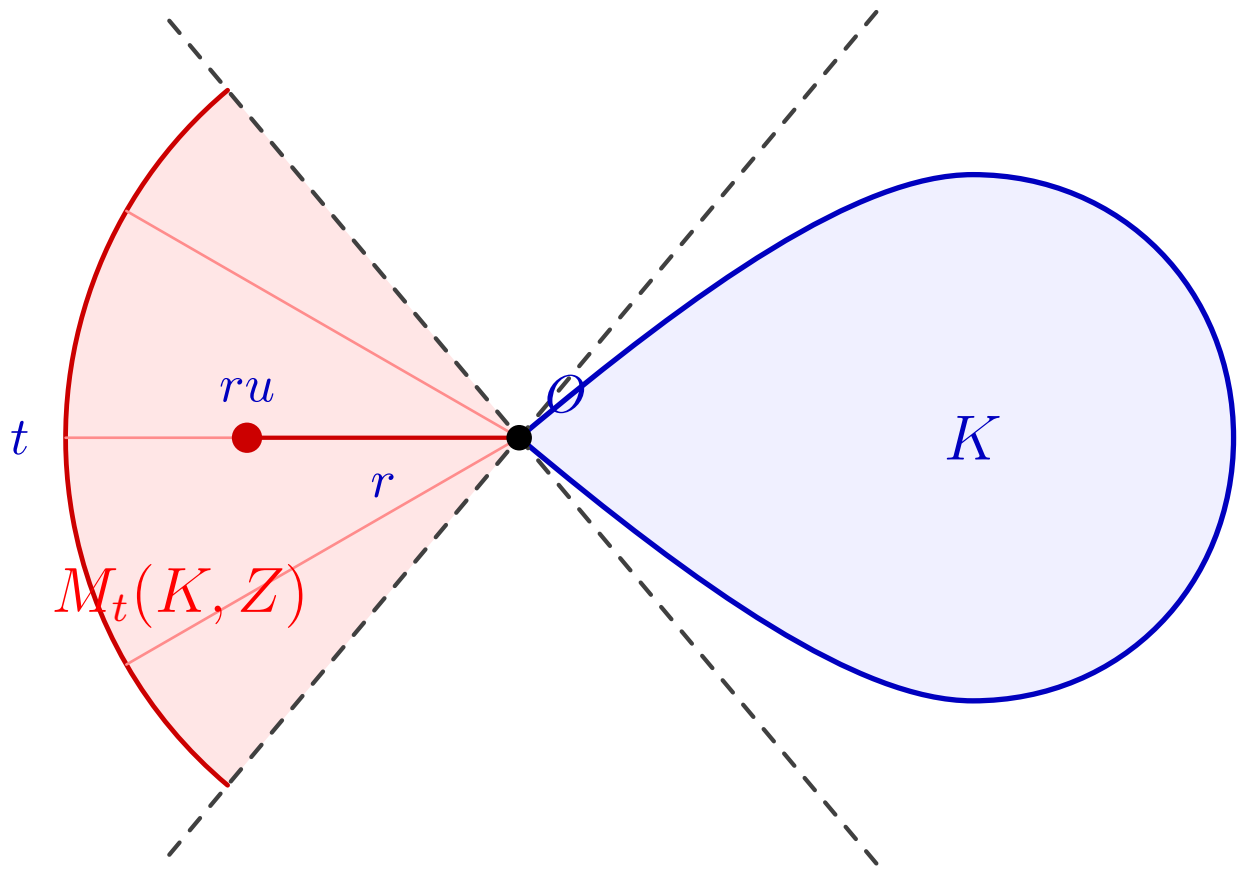

By polar integration,
$$
|M_{t}(K,Z)|=\int_{Z}\int_{0}^{t} r^{n}\,dr\,d\omega
=\frac{t^{n+1}}{n+1}\omega(Z).
$$
On the other hand, the local Steiner formula\DIFadd{~}\eqref{steiner} gives
$$
|M_t(K,Z)|=\sum_{j=0}^{n}\binom{n}{j}\frac{t^{n+1-j}}{n+1-j}S_{j}(K,Z).
$$
Comparing the coefficients of these two polynomials in $t$, we obtain \eqref{h2}.

We now turn to the convergence of the measures. Since $K_{i}\to K$ in the Hausdorff metric, the weak
continuity of area measures implies that
$$
\mu_{i}=dS_{n-k}(K_{i})\rightharpoonup\mu:=dS_{n-k}(K).
$$
In particular, the total masses of $\mu_{i}$ are uniformly bounded. Since $k<n$, we have $n-k\geq1$, and hence \eqref{h2} gives
$$
\mu(Z)=0.
$$

For any fixed $0<\eta<\underset{\S^{n}}{\max}\, h$, using \eqref{h1} and $0\leq\mathcal{C}_{i}\leq1$, we obtain
\begin{align*}
\|\mu_{i}-\widetilde{\mu}_{i}\|_{\mathrm{TV}}=\int_{\S^{n}}(1-\mathcal{C}_{i})\,d\mu_{i}\leq \mu_{i}(\{h\leq\eta\})+\|1-\C_{i}\|_{L^\infty(\{h\geq\eta\})}\mu_{i}(\S^{n}).
\end{align*}
By \eqref{h3}, the second term tends to zero as $i\to\infty$. Since $\{h\leq\eta\}$ is closed, the Portmanteau theorem \cite{mea}*{Theorem 8.2.3}
yields
$$
\limsup_{i\to\infty}\|\mu_{i}-\widetilde{\mu}_{i}\|_{\mathrm{TV}}\leq\mu(\{h\leq\eta\}).
$$
Letting $\eta\downarrow0$ and recalling that $\mu(Z)=0$, we conclude that
$$
\|\mu_{i}-\widetilde{\mu}_{i}\|_{\mathrm{TV}}\to0.
$$
Together with the weak convergence of $\mu_{i}$, for every $\psi\in C(\S^{n})$, we have
\begin{align*}
\left|\int_{\S^{n}}\psi d\tilde{\mu}_{i}-\int_{\S^{n}}\psi d\mu\right|&\leq \left|\int_{\S^{n}}\psi d(\tilde{\mu}_{i}-\mu_{i})\right|+\left|\int_{\S^{n}}\psi d\mu_{i}-\int_{\S^{n}}\psi d\mu\right|\\
&\leq \|\psi\|_{L^{\infty}}\|\mu_{i}-\widetilde{\mu}_{i}\|_{\mathrm{TV}}+\left|\int_{\S^{n}}\psi d\mu_{i}-\int_{\S^{n}}\psi d\mu\right|,
\end{align*}
this implies that
$$\mu_{i},\ \widetilde{\mu}_{i} \rightharpoonup dS_{n-k}(K).$$
Finally, restricting the weak equation
\eqref{eq:weak} to $\{h>0\}$ gives
$$
dS_{n-k}(K)=fh^{1-p}\,dS_{n-l}(K)\quad\text{on }\{h>0\}.
$$
Since $S_{n-k}(K,Z)=0$ and $w=0$ on $Z$, the preceding identity extends to the whole sphere as
$$
dS_{n-k}(K)=w\,dS_{n-l}(K).
$$

\noindent
{\bf Case 2: $k=n$.} In this case, $k-l=n-l$ and
$$
\mu_{i}=dS_{0}(K_{i})=d\omega.
$$
Consequently, \eqref{h1} becomes
$$
\widetilde{\mu}_{i}=\C_{i}\,d\omega.
$$
In view of \eqref{h3}, it remains to study the behavior of $\C_{i}$ on $Z$. We claim that
\begin{equation}\label{uniform-h-ep}
\frac{h_{i}}{\epsilon_i}\to 0\quad\text{locally uniformly on }\operatorname{int}Z,
\end{equation}
where $\operatorname{int}Z$ denotes the interior of $Z$ relative to $\S^{n}$. To prove this claim, let $D$ be an arbitrary nonempty compact subset of $\operatorname{int}Z$. By compactness, we may choose
$r\in(0,\frac{\pi}{4})$ sufficiently small such that
$$
\overline B_{r}(x)\subseteq\operatorname{int}Z,\quad \forall\ x\in D.
$$Since $h=0$ on $Z$ and $h_{i}\to h$ uniformly on
$\mathbb{S}^n$, we have $\underset{Z}{\sup}\,h_{i}\to0$.

Fix an arbitrary $\tau>0$. Recalling that $\beta=\frac{p-1}{k-l}\in(0,1)$, we deduce from the regularized equation \eqref{epi} and the Newton--Maclaurin inequality that
\begin{align}\label{d1}
\Delta h_{i}+nh_{i}=nH_{1}(W[h_{i}])\geq nH_{k-l}(W[h_{i}])^{\frac{1}{k-l}}=n(\phi_{i}+\d_{i})^{-(1+\beta)}h_{i}^\beta\frac{h_{i}}{h_{i}+\ep_{i}(\phi_{i}+\d_{i})}.
\end{align}
At every point where $h_{i}\geq\tau\ep_{i}$, the uniform upper bound $\phi_{i}+\d_{i}\leq A_{2}$ yields
\begin{equation}\label{d2}
\frac{h_{i}}{h_{i}+\ep_{i}(\phi_{i}+\d_{i})}\geq\frac{\tau}{\tau+A_{2}}.
\end{equation}
Then substituting \eqref{d2} into \eqref{d1}, we obtain
\begin{equation*}
\Delta h_{i}+nh_{i}\geq n A_{2}^{-(1+\b)}\frac{\tau}{\tau+A_{2}}h_{i}^{\b}:=2c_{\tau}h_{i}^{\b}.
\end{equation*}
Since $\b<1$ and $\underset{Z}{\sup}\,h_{i}\to0$, for all sufficiently large $i$ we have
\begin{equation}\label{d6}
\Delta h_{i}\geq h_{i}^{\b}(2c_{\tau}-nh_{i}^{1-\b})\geq c_{\tau}h_{i}^{\b}\quad\text{on }Z\cap\{h_{i}\geq\tau\ep_{i}\}.
\end{equation}

For $x\in D$, define the barrier function
$$
\varphi_{i}(u): =\tau\epsilon_i+M\operatorname{dist}(x,u)^{\frac{2}{1-\b}},\qquad u\in\overline B_{r}(x).
$$
where $M>0$ is to be determined later. Define $\rho=\operatorname{dist}(x,u)$,
the formula for the spherical Laplacian of a radial
function gives
\begin{align}\label{d3}
\Delta\varphi_{i}&=\frac{2M}{1-\b}(\frac{2}{1-\b}-1)\rho^{\frac{2}{1-\b}-2}+\frac{2M}{1-\b}(n-1)\rho^{\frac{2}{1-\b}-1}\cot\rho\notag\\
&\leq \frac{2M}{1-\b}(\frac{2}{1-\b}+n-2)\rho^{\frac{2\b}{1-\b}}
\end{align}
for $0<\rho<r<\frac{\pi}{4}$, where we have used $\rho\cot\rho\leq1$.
We may choose $M>0$ sufficiently small such that
\begin{equation}\label{d4}
M^{1-\beta}\frac{2}{1-\b}(\frac{2}{1-\b}+n-2)<c_{\tau}.
\end{equation}
From \eqref{d3} and \eqref{d4}, we derive
\begin{align*}
\Delta\varphi_{i}\leq c_{\tau}(M\rho^{\frac{2}{1-\b}})^{\b}\leq c_\tau\varphi_{i}^{\b}\quad \text{for}\ \ 0<\rho<r.
\end{align*}
Since $\frac{2}{1-\b}>2$, the barrier function is $C^{2}$ at the center. Moreover, at the center $x$, we have $\Delta\varphi_{i}(x)=0<c_\tau(\tau\ep_{i})^{\b}$.
Thus
\begin{equation}\label{d5}
\Delta\varphi_{i}<c_\tau\varphi_{i}^{\b}\quad\text{in }B_{r}(x).
\end{equation}

Since $\underset{Z}{\sup}\,h_{i}\to0$, there exists an integer $i_{0}$, such that for every $i\geq i_{0}$, \eqref{d6} holds and $\underset{Z}{\sup}\,h_{i}\leq M r^{\frac{2}{1-\b}}$. As $\overline B_{r}(x)\subseteq\operatorname{int}Z$,
it follows that
$$
h_{i}\leq\underset{Z}{\sup}\,h_i\leq Mr^{\frac{2}{1-\b}}<\tau\ep_{i}+Mr^{\frac{2}{1-\b}}=\varphi_{i}\quad\text{on }\partial B_{r}(x)
$$
for every $x\in D$ and $i\geq i_{0}$. We next show that
$$
h_{i}\leq\varphi_{i}\quad\text{in }\overline B_{r}(x)
$$
for every $x\in D$ and $i\geq i_{0}$. Otherwise, $h_{i}-\varphi_{i}$ would attain a positive maximum at some interior point $u_{*}\in B_{r}(x)$. At $u_{*}$, we have 
$$
h_{i}(u_{*})>\varphi_{i}(u_{*})\geq\tau\ep_{i}.
$$
Since $u_{*}\in Z$, both \eqref{d6} and \eqref{d5} hold at $u_{*}$. The second derivative test at $u_{*}$ yields
\begin{align*}
0\geq\Delta(h_{i}-\varphi_{i})(u_{*})>c_\tau\big(h_{i}(u_{*})^{\b}-\varphi_{i}(u_{*})^{\b}\big)>0,
\end{align*}
which is a contradiction. In addition, at the center $x$, we obtain 
$$h_{i}(x)\leq\varphi_{i}(x)=\tau\ep_{i}\qquad \text{for every }x\in D,\ i\geq i_0.$$
Therefore, we conclude that
$$
0\leq\sup_{x\in D}\frac{h_{i}(x)}{\epsilon_{i}}\leq\tau\qquad\text{for every }i\geq i_{0}.
$$
Since $\tau>0$ and the compact subset $D\subseteq\operatorname{int}Z$ were chosen arbitrarily, we obtain \eqref{uniform-h-ep}.
Recalling that $\phi_i+\d_i\geq A_{1}$ and $f/(\phi_i+\d_{i})^{k-l+p-1}\leq 1$, we have
\begin{align*}
0\leq\C_{i}&=\frac{f}{(\phi_{i}+\d_{i})^{k-l+p-1}}\left(\frac{h_{i}/\ep_{i}}{h_{i}/\ep_{i}+(\phi_{i}+\d_{i})}\right)^{k-l}\\
&\leq\frac{1}{A_{1}^{k-l}}\left(\frac{h_{i}}{\ep_{i}}\right)^{k-l}.
\end{align*}
This, together with \eqref{uniform-h-ep}, implies that
$$
\C_{i}\to 0\quad\text{locally uniformly on }\operatorname{int}Z.
$$
We next show that the spherical boundary of $Z$ has zero spherical measure. Since $0\in K$,
the definition of the support function gives 
$$Z=\mathbb{S}^{n}\cap\mathcal{N}_{K}(0),$$
where
$$
\mathcal{N}_{K}(0)=\{z\in\mathbb{R}^{n+1}:\langle x,z\rangle\leq0
\text{ for every }x\in K\}
$$
denotes the closed normal cone of the convex body $K$ at the origin.
Then, we have
$$
\{tu:u\in\partial_{\S^{n}}Z,\ 1<t<2\}\subseteq\partial\mathcal{N}_{K}(0).
$$
Since the boundary of a convex set has zero ambient Lebesgue measure, polar integration yields
\begin{align*}
0&=\left|\{tu:u\in\partial_{\mathbb{S}^{n}}Z,\ 1<t<2\}\right|=\int_{\partial_{\mathbb{S}^{n}}Z}\int_{1}^{2} t^{n}\,dt\,d\omega\\
&=\frac{2^{n+1}-1}{n+1}\omega(\partial_{\mathbb{S}^{n}}Z).
\end{align*}
Hence, we have $\omega(\partial_{\mathbb{S}^{n}}Z)=0$. Since $h\geq0$ and $Z=\{h=0\}$ is closed, we have
the disjoint decomposition
$$
\mathbb{S}^{n}=\{h>0\}\cup\operatorname{int}Z\cup\partial_{\mathbb{S}^{n}}Z.
$$
By \eqref{h3}, we have $\C_{i}(u)\to1$ for every $u\in\{h>0\}$ and the locally uniform convergence of $\C_{i}$ to zero on $\operatorname{int}Z$ implies that $\C_{i}(u)\to0$ for every $u\in\operatorname{int}Z$. Since $\omega(\partial_{\mathbb S^n}Z)=0$, it follows
that
$$
\C_{i}\to\mathbf{1}_{\{h>0\}}\quad \omega\text{-almost everywhere on }\mathbb{S}^{n}.
$$

Define
$$g_{i}(u)=\left|\C_{i}(u)-\mathbf{1}_{\{h>0\}}(u)\right|.
$$
Then $g_{i}$ is measurable and $g_{i}\to0$ $\omega$-almost everywhere on $\mathbb{S}^{n}$. Moreover, since $0\leq\C_{i}\leq1$ and $0\leq\mathbf{1}_{\{h>0\}}\leq1$, we have $0\leq g_{i}\leq1$ on $\S^{n}$. Hence, by the Lebesgue dominated convergence theorem,
$$
\lim_{i\to\infty}\int_{\mathbb{S}^{n}}\left|\C_{i}-\mathbf{1}_{\{h>0\}}\right|\,d\omega=\int_{\mathbb{S}^{n}}\lim_{i\to\infty}g_{i}\,d\omega=0.
$$
Therefore, we obtain
\begin{align*}
\left\|\widetilde{\mu}_{i}-\mathbf{1}_{\{h>0\}}\,d\omega\right\|_{\mathrm{TV}}=\int_{\mathbb{S}^{n}}\left|\C_{i}-\mathbf{1}_{\{h>0\}}\right|\,d\omega\to0.
\end{align*}
This establishes \eqref{di}. Moreover, the difference between the weak limits of the two sequences of measures in part (2) is given by
$$
d\omega-\mathbf{1}_{\{h>0\}}\,d\omega
=\mathbf{1}_{Z}\,d\omega.
$$
In particular, the total mass of the difference measure is
$$
\int_{\S^{n}}\mathbf{1}_{Z}\,d\omega=\omega(Z).
$$
This completes the proof.
\end{proof}
\section*{Conflict of Interest Statement}
The authors declare that they have no conflict of interest.

\section*{Data Availability Statement}
No datasets were generated or analyzed during the current study.

\end{document}